\documentclass[11pt,a4paper,reqno]{amsart}
\usepackage[T1]{fontenc}
\usepackage[utf8]{inputenc}
\usepackage{lmodern}
\usepackage{amsmath,amssymb,amsthm,mathtools}
\usepackage[margin=30mm,top=28mm,bottom=28mm,headheight=14pt,headsep=13pt]{geometry}
\usepackage{microtype}
\DeclareMicrotypeSet[expansion]{textonly}{encoding=T1,family=lmr}
\UseMicrotypeSet[expansion]{textonly}
\usepackage{xcolor}
\definecolor{ink}{rgb}{0.08,0.22,0.34}
\usepackage[unicode,bookmarksopen=true,bookmarksnumbered=true,
 colorlinks=true,linkcolor=ink,citecolor=ink,urlcolor=ink]{hyperref}
\hypersetup{pdftitle={Bases in complemented subspaces of nuclear Köthe spaces of Dragilev classes (d1) and (d2)},pdfauthor={Wiesław Śliwa},pdfsubject={Functional analysis}}
\usepackage{bookmark}
\newtheorem{major}{Theorem}

\newtheorem{theorem}{Theorem}[section]
\newtheorem{lemma}[theorem]{Lemma}
\newtheorem{proposition}[theorem]{Proposition}
\newtheorem{corollary}[theorem]{Corollary}
\theoremstyle{remark}
\newtheorem{remark}[theorem]{Remark}
\numberwithin{equation}{section}
\newcommand{\N}{\mathbb N}
\newcommand{\R}{\mathbb R}
\newcommand{\C}{\mathbb C}
\newcommand{\K}{\mathbb K}
\newcommand{\HH}{\mathcal H}
\newcommand{\YY}{\mathcal Y}
\newcommand{\one}{\mathbf 1}
\newcommand{\rank}{\operatorname{rank}}
\newcommand{\tr}{\operatorname{tr}}
\newcommand{\diag}{\operatorname{diag}}
\newcommand{\spn}{\operatorname{span}}
\newcommand{\Aut}{\operatorname{Aut}}
\newcommand{\dI}{(d_1)}
\newcommand{\dII}{(d_2)}
\newcommand{\bnd}{\lesssim}
\newcommand{\nn}[1]{\lVert #1\rVert}
\newcommand{\ip}[2]{\langle #1,#2\rangle}
\newcommand{\doi}[1]{\href{https://doi.org/#1}{doi:\nolinkurl{#1}}}
\newcommand{\step}[1]{\par\smallskip\noindent\emph{#1.}\enspace}
\newcommand{\amp}[2]{\nn{#1}_{0\to #2}}
\newcommand{\smo}[2]{\nn{#1}_{[#2]}}
\newcommand{\wmo}[2]{|#1|_{(#2)}}
\newcommand{\cut}{\mathbf 1_{[1/2,1]}}
\newcommand{\e}{\mathrm e}
\allowdisplaybreaks[2]
\begin{document}
\title[Bases in complemented subspaces of nuclear K\"othe spaces]
{Bases in complemented subspaces of nuclear K\"othe spaces
of Dragilev classes \texorpdfstring{$\dI$ and $\dII$}{(d1) and (d2)}}
\author[W. \'Sliwa]{Wies\l aw \'Sliwa}
\address{Institute of Mathematics, University of Rzesz\'ow, Poland}
\email{wsliwa@ur.edu.pl}
\date{28 December 2026}
\subjclass[2020]{Primary 46A35, 46A45. Secondary 46A04, 46A11, 46B70}
\keywords{Nuclear Fr\'echet space, K\"othe space, regular basis, complemented subspace, spectral projection, interpolation on cones, positive projection, Dragilev space, power series space}
\begin{abstract}
Let $E$ be a nuclear K\"othe space with a regular canonical basis
of Dragilev class $\dI$ or $\dII$. We give a new proof that every
complemented subspace of $E$ has an absolute Schauder basis.
Every continuous projection on $E$ is conjugate to a coordinate
projection.

In particular, we prove that every complemented subspace of a
nuclear Dragilev space $L_f(a,r)$, and hence of any nuclear power
series space $A_p(a)$, $p\in\{1,\infty\}$, has an absolute Schauder
basis. This holds for the space $s$ of rapidly decreasing sequences.

Our proof uses spectral projections on finite intervals.
We give counterexamples to the interpolation principle used in
earlier proofs. In each class we construct a positive projection
and fix a defining scale. For every admissible choice of auxiliary
weights, no ordering of any resulting common orthogonal basis
is a Schauder basis of the range.

For products of two spaces of opposite classes, a lemma on two
projections yields conjugacy to a coordinate projection and
absolute bases of both the range and the kernel. On finite
products of nuclear Dragilev spaces with a common defining
function and nuclear power series spaces of either type, every finite
family of commuting projections is simultaneously conjugate to a
family of coordinate projections. For any positive projection on
a K\"othe space $\lambda^1(A)$, a subfamily of its columns is an
absolute basis of its range.
\end{abstract}
\maketitle

\section{Introduction and main results}\label{intro}

Every vector in the range of a continuous projection $P$ on a
K\"othe space has the expansion $x=\sum_i x_iPe_i$. The columns
$Pe_i$ may be redundant. We seek a basis of the range.
For Pe\l czy\'nski's problem and its history see
\cite[pp.~1463--1464]{DK}.

A central case is the space $s$ of rapidly decreasing sequences.
Kondakov \cite[Theorem~2, p.~83 of the Russian original]{K00}
stated that every nuclear complemented subspace of a power series
space of infinite type has a basis and is isomorphic to a coordinate
subspace. He explicitly noted the consequence for $s$. The argument
in that note rests on its Theorem~1, which is stated without proof.
Kondakov and Efimov \cite[pp.~50 and~61]{KE03} also cite a manuscript
deposited with VINITI in 1998 (no.~3653-B98). Vogt
\cite[p.~355 and reference~8]{V03} expressed reservations about the
proof in that manuscript. We have not had access to the deposited manuscript.
The argument outlined for power series spaces in
\cite[pp.~1307 and~1309]{K01} concerns projections satisfying a
linear bound on the loss of indices in a fixed scale of norms.

For class $\dII$, Dronov \cite[Theorems 2.1 and 2.2]{D}
stated the existence of an absolute basis and a conclusion about
quasi-equivalence. Dronov and Kaplitskii \cite[Theorems 2 and 3]{DK}
gave the corresponding statements for $\dI$. Vogt
\cite[pp.~3 and 6]{V} proposed a shorter argument in the latter
class. Our discussion of \cite{V} concerns the argument for projections.
The more general question for operators with closed range is outside
the scope of this paper.

The proposed construction uses two Hilbert completions of a dense
linear subspace of the range. It selects a common orthogonal basis
and seeks equicontinuity of its partial sums by interpolation on cones.
The construction in \cite{D} requires a domain correction, as explained in
Section~\ref{domain}. Dronov and Kaplitskii
\cite[pp.~90--94]{DK22} later proposed an approach to the problem
for arbitrary nuclear K\"othe spaces with a regular basis.
On p.~94 they claim that the existence of a basis follows from
an interpolation theorem for positive operators on cones stated
on p.~92. We examine this claim in Sections~\ref{cones} and~\ref{bad}.

We separate the question of existence from the choice of a particular
basis. Section~\ref{cones} gives counterexamples to the interpolation
principle, including the version addressed in the recent correction
\cite{KD26}. In Section~\ref{bad} we show that the required estimates
also fail on the cones built from the projections in the basis
arguments. Even on $s$, the nonzero columns of a positive projection
can form an absolute basis while every ordering of the proposed
orthogonal system fails for the chosen defining scale.
Appendix~\ref{positive} gives a rule for choosing a basis from the
columns of any positive projection on $\lambda^1(A)$.
Appendix~\ref{applications} applies Theorem~\ref{main} to two
arguments in the literature that use \cite[Theorem~2]{DK} for $s$.

\subsection{Notation and hypotheses}
Throughout, $\K=\R$ or $\C$, and $\N=\{1,2,\ldots\}$. For a strictly
positive weight $v$ write
\[
 H(v)=\ell_2(v),\qquad \nn{x}_v^2=\sum_i v(i)^2|x_i|^2,\qquad
 |x|_v=\sup_i v(i)|x_i|.
\]
Write $H=\ell_2$ with norm $\nn{\cdot}$, and $c_0(v)=\{x:v(i)x_i\to0\}$.
Inner products are linear in the first variable. The symbol $\bnd$
allows a constant independent of the coordinate and block indices.
We specify any further uniformity when it is needed.

Let $A=(a_r(i))_{r,i\ge1}$, with $0<a_r\le a_{r+1}$. We consider
\[
 E=\lambda^1(A)=\{x:\ \textstyle\sum_i |x_i|a_r(i)<\infty
                                  \text{ for every }r\}.
\]
Regularity and nuclearity mean, respectively,
\begin{equation}\label{reg}
 \frac{a_r(i+1)}{a_{r+1}(i+1)}\le\frac{a_r(i)}{a_{r+1}(i)},\qquad
 \forall r\ \exists s>r\quad \sum_i\frac{a_r(i)}{a_s(i)}<\infty .
\end{equation}
For the latter criterion see \cite[Proposition 1]{DK}.
We use the following conventions for the two classes
\cite[p.~13]{D}, \cite[(2.4)]{DK}.
\begin{align}
 (d_1)\quad& \exists p\ \forall r\ \exists s\qquad
                  a_r^2\bnd a_p a_s, \label{def1}\\
 (d_2)\quad& \forall r\ \exists s\ \forall t\qquad
                  a_r a_t\bnd a_s^2 . \label{def2}
\end{align}
In \cite[p.~13]{D} the base index in \eqref{def1} is $1$, as we
may arrange by discarding the rows preceding $p$.
The constants in \eqref{def2} may depend on $r,t$. The index $s$
is chosen before $t$. All conditions concern the same representation.
The formulation of regularity in \cite[p.~13]{D} requires for every
$r$ some $s>r$ with $a_r(i)/a_s(i)$ decreasing to zero. Following
these indices recursively gives the first condition in \eqref{reg}
on a cofinal subsequence. The other conditions pass to such a
subsequence by increasing the upper indices, including $p$ in
\eqref{def1} if necessary.

One can also allow $b_r(i)\le C_r b_r(j)$ for $i\le j$, where
$b_r=a_{r+1}/a_r$ and $C_r\ge1$. Keep $a_1$ and reconstruct the
rows using $\max_{l\le i} b_r(l)$ in place of $b_r(i)$. The new
$r$th row lies between $a_r$ and $(\prod_{k<r} C_k)a_r$. Thus the
topology and the two class conditions are unchanged.

The coordinate projection onto $J\subseteq\N$ is $D_J$, and $E_J=D_JE$.
We write $D_n=D_{[1,n]}$, $D_{>n}=I-D_n$, and use similar notation
for other intervals.

All operators are linear. A projection is a continuous idempotent.
Positivity refers to the coordinate order.
A basis means a Schauder basis. It is \emph{absolute} if for every
expansion $x=\sum_j c_j u_j$ and every continuous seminorm $p$,
$\sum_j |c_j|p(u_j)<\infty$. We allow finite bases and the empty
basis of the zero space. Two bases are quasi-equivalent if, after
a permutation and individual nonzero scalar multiplications, the
map taking one to the other extends to a topological isomorphism.

\begin{major}\label{main}
Assume \eqref{reg} and either \eqref{def1} or \eqref{def2}.
Let $P$ be a continuous linear projection on $E$.
\begin{enumerate}
\item[\rm (i)] $P(E)$ has an absolute basis.
\item[\rm (ii)] There is a set $J\subseteq\N$ such that for every
basis $(x_j)_{j\in\Lambda}$ of $P(E)$ there are $V\in\Aut(E)$,
a bijection
$j\mapsto i_j$ of $\Lambda$ onto $J$ and $\lambda_j>0$ such that
\[
          VPV^{-1}=D_J,\qquad Vx_j=\lambda_j e_{i_j}\quad(j\in\Lambda).
\]
In particular $P(E)\simeq E_J$.
\end{enumerate}
\end{major}

For $s$ we may take $a_r(i)=(i+1)^{r-1}$. These weights satisfy
\eqref{reg} and \eqref{def1} with $p=1$. To the best of our knowledge,
the present paper gives the first correct proof that every
complemented subspace of $s$ has a Schauder basis.

The main step is Theorem~\ref{main}(i). For (ii) we use the quasi-equivalence theorem
of Crone and Robinson \cite{CR,Dj} in $E$ and then in $E_J$.
The set $J$ is independent of the prescribed basis.
Section~\ref{conclude} explains why the words \emph{a part of the basis}
are essential in interpreting \cite[Theorem 2.2]{D}.

\begin{major}\label{mixed}
Let $E=\lambda^1(a)$ and $F=\lambda^1(b)$ be nuclear K\"othe spaces
with regular canonical bases. Suppose that $E$ is of class $\dI$
and $F$ of class $\dII$. For every continuous projection $P$ on
$X=E\times F$ there are sets $I,J\subseteq\N$ and an automorphism
$V$ of $X$ such that
\[
             VPV^{-1}=D_I\oplus D_J .
\]
In particular $P(X)\simeq E_I\times F_J$ and
$\ker P\simeq E_{\N\setminus I}\times F_{\N\setminus J}$.
Both spaces have absolute bases.
\end{major}

The product principle for absolute bases was stated by Djakov,
Terzio\u{g}lu, Yurdakul and Zahariuta \cite[Proposition~5.1 and
Theorem~5.3]{DTYZ}. For $p=1$ the factors are ordered as $(F,E)$.
Each factor must have the strong Pe\l czy\'nski property, that is,
every complemented subspace must have an absolute basis. Here this
follows from Theorem~\ref{main}(i). Our independent proof also
conjugates the given projection on the ambient space.

For earlier decomposition results see Prada \cite{P}. Kondakov
\cite[Theorem~1]{K04} treated structurally incomparable factors.
Kondakov and Efimov proved a decomposition theorem for structurally
different Fr\'echet spaces \cite[Theorem~1]{KE} and a basis theorem
for products of Hilbertian K\"othe spaces under additional conditions
on the weights \cite[Theorem~2]{KE}.

\subsection{Outline of the proofs}
For $\dI$ the orthogonal projection obtained in a suitable Hilbert
completion acts continuously on a space contained in $H$. We cut its
matrix approximately into blocks, correct the cuts and then pass to a
limit of isomorphisms. An estimate for one factor must be obtained
before the next block partition is known. For $\dII$ the Hilbert space
is instead densely embedded in the Fr\'echet space. Here the cuts need
not be nested. A comparison of finite Gram operators rules out redundant
vectors at each step. Finite blocks can then be subdivided until
arbitrary Hilbert contractions within each block have the estimates
needed at a prescribed level.

Section~\ref{two} proves Theorem~\ref{mixed} by a lemma on two
projections. Section~\ref{dragilev} applies both theorems to
nuclear Dragilev spaces. In particular, Theorem~\ref{finiteproduct}
allows arbitrary parameters in a finite product of spaces $L_f(a,r)$
with $f$ fixed. The proofs of Theorems~\ref{main} and~\ref{mixed}
are independent of Sections~\ref{cones} and~\ref{bad}. Readers
interested only in the existence proof may proceed directly
to Section~\ref{normal}.

\section{The interpolation step}\label{cones}

Work over $\R$ in this section. We use $c_0(v)$ in the sense that
$v(i)x_i\to0$, in accordance with the verbal definition in
\cite[p.~1465]{DK}. Put $X_t=c_0((i^t)_i)$ and
$p_t(x)=\sup_i i^t|x_i|$ for $0\le t\le2$. For $0<t<2$ the triple
$(X_0,X_2,X_t)$ interpolates relative to itself with constant one.
Indeed, for each row $(u_{ij})_j$ of a matrix bounded at both endpoints,
H\"older's inequality gives
\[
 \sum_j |u_{ij}|(i/j)^t
 \le \left(\sum_j |u_{ij}|\right)^{1-t/2}
      \left(\sum_j |u_{ij}|(i/j)^2\right)^{t/2}.
\]
The columns lie in $X_2$. Density of $c_{00}$ in $X_t$ gives the assertion.

Consider the following two ways of restricting the domain of an endpoint
bound. Let $K$ be a cone of nonnegative sequences closed under coordinatewise
minima, with $K\cap X_2$ containing a strictly positive sequence and
having dense linear span in $X_2$. For a continuous linear $U:X_0\to X_0$ one
assumes
\begin{equation}\label{end}
      p_0(Ux)\le p_0(x),\qquad p_2(Ux)\le p_2(x)
\end{equation}
on the positive parts of the respective domains, with one of these
domains restricted to $K$. The asserted conclusion
\cite[Theorems 3.2 and 3.3]{KD0}, \cite[Theorem 1.1]{D},
\cite[Theorem 1]{DK} is a bound
$p_t(Ux)\le C_t p_t(x)$ on $K\cap X_t$, uniform in $K$ and $U$.
The cone here is intermediate in either case by the nested inclusions.

\begin{proposition}\label{rankone}
There exist a single cone $K$ as above and a single vector
$x\in K\cap\bigcap_{0<t<2}X_t$ for which the uniform bound fails
simultaneously for all $0<t<2$ under either restriction in
\eqref{end}, even for positive rank-one operators. With the restriction
at $X_2$, a single positive compact operator on $X_0$ can send $x$
outside every $X_t$, $0<t<2$.
\end{proposition}
\begin{proof}
For $m\ge2$ choose successive triples
$i=i_m\ge2$, $j=j_m=i^m$, $l=l_m=j^m$, with $l_m<i_{m+1}$.
Put $\epsilon_m=(j_m/l_m)^2$ and
\[
 K=\{y\ge0:\epsilon_m y_{i_m}\le y_{l_m}\le
                         2\epsilon_m y_{i_m}\text{ for all }m\}.
\]
This cone is closed under minima. Writing $\epsilon=\epsilon_m$,
both $e_i+\epsilon e_l$ and $e_i+2\epsilon e_l$ lie in $K$, so
the span of $K\cap X_2$ contains $c_{00}$. A strictly positive
member of $K\cap X_2$ is given by $h_i=1/(ij^2)$, $h_l=1/(il^2)$
on each triple and $h_n=n^{-3}$ elsewhere.

Set $U_my=y_i e_j$ and $V_my=(2\epsilon)^{-1}y_l e_j$.
For $U_m$ the first bound in \eqref{end} holds on $X_0$ and the
second on $K\cap X_2$ since $j^2=\epsilon l^2$. For $V_m$ the first
holds on $K\cap X_0$ and the second on $X_2$. Take
\[
 x=\sum_{m\ge2} i_m^{-2}(e_{i_m}+\epsilon_m e_{l_m})\in K.
\]
At level $0<t<2$ its nonzero weighted coordinates on the triple are
$i^{t-2}$ and $i^{-m^2(2-t)+2m-2}$, both tending to zero. Yet
\[
             p_t(U_mx)=2p_t(V_mx)=i^{mt-2}\longrightarrow\infty .
\]
Finally $U=\sum_{m\ge2}m^{-1}U_m$ is a norm limit of finite-rank
contractions on $X_0$ by disjointness. For $y\in K\cap X_2$ we have
$j^2(Uy)_j\le l^2y_l/m\to0$, giving the second bound as well.
But $j^t(Ux)_j=i^{mt-2}/m\to\infty$ for each $0<t<2$.
\end{proof}

\step{Scope of the counterexample}
In \cite[Theorems~3.2 and~3.3]{KD0} use the singleton family
$\{K\}$ and take
$E_0=F_0=X_0$, $E_1=F_1=X_2$ and $E=F=X_t$. The operator $U$
contradicts the conclusion of Theorem~3.2 even for a fixed cone
and a single operator. The $V_m$ contradict the uniform estimate
in Theorem~3.3. In the latter direction each individual continuous
operator on $X_0$ satisfying the full positive $X_2$ bound acts on
$X_t$, since positive and negative parts give boundedness on $X_2$.

In \cite[pp.~108--111 of the Russian original]{KD} the $U_m$
contradict the uniform estimates in Theorems~1 and~2, and the $V_m$
contradict the estimate in Theorem~3. Since
$c_{00}\subset\spn(K\cap X_2)\subset\spn(K\cap X_0)$, both spans are
dense in the space $\omega$ of all sequences with the product topology,
as required in Theorems~2 and~3. The reversed order of the domain endpoints in their full
interpolation hypothesis causes no difficulty here. A map
bounded from $X_0$ to $X_2$ acts on $X_t$ by the inclusions
$X_2\subset X_t\subset X_0$. Since $U$ is positive, it also disproves
the conjecture in \cite[p.~112]{KD} for a common cone at both endpoints.

\step{Positive operators on a common cone}
Dronov and Kaplitskii stated this principle as a theorem in
\cite[p.~92]{DK22}, deferring the proof to a separate paper.
They require the endpoint estimates only on $K\cap X_0$ and
$K\cap X_2$, respectively. For the singleton family $\{K\}$ in
Proposition~\ref{rankone}, all three cone hypotheses hold and
$K\cap X_t$ is intermediate by inclusion. Both endpoint constants
can be taken equal to one. The positive compact operator $U$ fails
even to map $K\cap X_t$ into $X_t$. The family $(U_m)$ of positive rank-one operators
contradicts the uniform estimate in \cite[(1)]{DK22}.

As in \cite[p.~1465]{DK}, the verbal definition of $c_0(a)$ in
\cite[p.~91]{DK22} refers to weighted convergence to zero, while
the displayed norm condition alone gives $\ell_\infty(a)$. Even
under the latter reading, the uniform assertion fails. Retain only
the $m$th pair of inequalities defining $K$, obtaining $K_m$.
Then $K_m\cap\ell_\infty((i^2)_i)$ spans the entire endpoint space,
since only two coordinates are constrained. The full interpolation
estimate still follows from the row calculation above by truncating
the input, which tends to zero at the unweighted level for $t>0$.
The same $x$ and $U_m$ contradict uniformity over the family $\{K_m\}$.

\step{The correction of 2026}
Kaplitskii and Dronov \cite[pp.~221--222]{KD26} justify the choice
of a nonnegative approximant $f$ to the finitely supported vector
$f_0$ in the proof of \cite[Theorem~3.2]{KD0}. They leave the
statement unchanged and note that the correction had already been
incorporated in the English translation. We show that the later inequality
\cite[(3.8), p.~169 of the Russian original]{KD0} fails even when
$f=f_0$.

For this calculation alone use the notation of \cite[pp.~166--169]{KD0}.
Take $a_0(n)=b_0(n)=n^{-2}$, $a_1=b_1=1$, $a(n)=b(n)=n^{-1}$ and
\[
           Q=\{y\ge0:y(4)\ge4y(1)\},\qquad Ty=4y(1)e_2 .
\]
The full triples interpolate by the diagonal change $y(n)\mapsto
n^{-2}y(n)$ and the first calculation of this section. The cone
is closed under minima and contains a strictly positive null sequence.
Its intersection with $c_0$ spans $c_0$. Indeed, given $x\in c_0$,
subtract $x(1)(e_1+4e_4)$ and take positive and negative parts.
The two endpoint bounds hold with $M_0=M_1=1$, since
$4b_0(2)=1$ and $4y(1)\le y(4)$ on $Q$. Since $\nn{T}_{E_1\to F_1}=4$, setting
$\delta=1/10$ gives $M_1^\delta=1+5\delta=3/2$ in \cite[(3.6)]{KD0}.

Let $N_0\ge4$, $f=f_0=(1+1/(2N_0))\one_{[1,N_0]}$,
$f^-(4)=8$, $f^-(n)=1/n$ for $n\ne4$ and $f^+=f^-+f_0$.
Both $f^\pm$ are strictly positive elements of $Q\cap c_0$.
Write $P_N$ for truncation to the first $N$ coordinates, $L_N=P_N\omega$
and $L_N^+=\{u\in L_N:u\ge0\}$. Recall that $Q_N$ consists of
the truncations of strictly positive $y\in Q\cap c_0$ with
$\nn{(I-P_N)y}_\infty\le\delta y(1)$. Put
\[
  \widehat Q_N=Q_N-\R_+ f^-,\qquad
  K_N^+=\{z\in L_N^+-\R_+ f^-:P_Nz\ge0\},\qquad
  \widetilde Q_N=\widehat Q_N\cap K_N^+ .
\]
Here $\R_+=[0,\infty)$ and $y\preceq x$ means $x-y\in K_N^+$. Set
\[
 v=P_N(f^--4e_4),\qquad
 x_1=2v-f^-,\qquad x_2=v+P_Nf^--f^-=x_1+4e_4 .
\]
For all large $N$, $v,P_Nf^-\in Q_N$. Indeed, both untruncated
vectors belong to $Q$, have first coordinate one and have tails of
supremum norm less than $\delta$. Thus $x_i=u_i-f^-$ with
$u_1=2v$, $u_2=v+P_Nf^-$ in $Q_N$, and $P_Nx_i\ge0$. This gives
$x_1,x_2\in\widetilde Q_N$ and $x_2-x_1=4e_4\in L_N^+$.
Also $v\preceq x_2$ because
$x_2-v=P_Nf^--f^-\in K_N^+$.

Recall that $\Psi_2(x)$ is the supremum of
$\widetilde\varphi_2(y)$ over $y\in\widetilde Q_N$ with $y\preceq x$.
Such $y$ satisfy $0\le P_Ny\le P_Nx$. Hence every admissible
extension of $\varphi_2(u)=4u(1)$ from $L_N$, subject to
$\widetilde\varphi_2(y)\le M_1^\delta\nn{P_Ny}_\infty$ on
$\widehat Q_N$, gives
\[
 \Psi_2(x_2)\ge\varphi_2(v)=4,\qquad
 \Psi_2(x_1)\le M_1^\delta\nn{P_Nx_1}_\infty=3/2 .
\]
Consequently
\[
 b_0(2)|\Psi_2(x_2)-\Psi_2(x_1)|\ge5/8
           >1/4=M_0\nn{x_2-x_1}_0 ,
\]
contrary to \cite[(3.8)]{KD0}. To see where the comparison fails,
take the extension $\widetilde\varphi_2(u-\lambda f^-)=4u(1)-8\lambda$
for $u\in L_N$. It is well defined since $f^-\notin L_N$.
For $u\in Q_N$, $4u(1)\le u(4)$ and $f^-(4)=8$, so this
extension is bounded above on $\widehat Q_N$ by the fourth coordinate.
It is therefore admissible, and $y'=v$ attains the supremum for $x_2$. The comparison on p.~169 of \cite{KD0} would require
$y''=\min(u_1,v)=v\preceq x_1$, whereas $v(4)=4>x_1(4)=0$.

\section{The particular systems in the basis proofs}\label{bad}

We now test the operators occurring in the applications. All the
matrices defining the projections below are real and nonnegative.
We test the cone estimates on real sequences. The conclusions
about bases hold over both $\R$ and $\C$.

\subsection{Two Hilbert completions}
Use $a_1=1$, $G_r=c_0(a_r)$, $H_r=H(a_r)$, and abbreviate their norms
to $|\cdot|_r$ and $\nn{\cdot}_r$. We arrange
\begin{equation}\label{half}
 L_r=\sum_i a_r(i)/a_{r+1}(i)<\infty,\qquad
 \nn{Px}_r\le\tfrac12 |x|_{r+1}.
\end{equation}
Since the matrix of $P$ is positive, $|P|=P$ for the entrywise modulus.
This is the normalization in \cite[(2.5)]{D}, \cite[(3.8)]{DK}
and condition 5 of \cite{V}. Let
\begin{equation}\label{weightB}
 B_i^2=\sum_k\delta_k^2 a_k(i)^2<\infty,\qquad
 \delta_k>0,\quad H_\infty=H(B),\quad G_\infty=c_0(B).
\end{equation}
Use $\nn{\cdot}_\infty$ and $|\cdot|_\infty$ for their respective
norms. Since $B\ge\delta_{r+1}a_{r+1}$, $H_\infty\subset G_\infty
\subset E$. For $F=P(E)$ and any linear subspace
\[
              P(c_{00})\subset L\subset F\cap H_\infty
\]
take the closures $F_1,F_\infty$ of $L$ in $H_1,H_\infty$, respectively.
The embedding $J:F_\infty\hookrightarrow F_1$ is compact with dense
range, since $B_i\to\infty$ and $J(F_\infty)$ contains $L$. Apply the
spectral theorem to $J^*J$. Its kernel is zero. Normalize the images
of its orthonormal eigenvectors in $F_1$. By density we obtain a
common orthogonal basis $(f_\nu)$, orthonormal in $F_1$. Put
\[
 P_{n,\sigma}x=\sum_{\nu=1}^n \sigma_\nu\ip{Px}{f_\nu}_{H_1} f_\nu,
 \qquad \sigma_\nu\in\{-1,1\}.
\]
Write $P_n$ for all signs positive. For $r\ge2$ set
\[
 J_r=\frac{a_{r+1}}{a_r},\qquad
 J'_r=\begin{cases}1/a_{r+2}&\text{in \cite{DK,V}},\\
                    a_r/a_{r+2}&\text{in \cite{D}},\end{cases}
\]
where weights act diagonally, and define
\begin{equation}\label{conespecific}
 A_{r,N}=J_r P J'_r D_N,\qquad K_{r,N}=\{x\ge0:A_{r,N}x\le x\},
 \qquad S_{n,r,N}=P_n J'_r D_N .
\end{equation}
The disputed estimates, with constants independent of $n,N$, are
\begin{align}
 |S_{n,r,N}x|_r&\le C_r |x|_r
       &&(x\in K_{r,N}\cap G_r), \label{want1}\\
 |S_{n,r,N}x|_{r-1}&\le C_r |x|_r
       &&(x\in K_{r,N}\cap G_r), \label{want2}
\end{align}
with \eqref{want1} used in \cite[pp.~1477--1478]{DK} and
\cite[p.~6]{V}, and \eqref{want2} in \cite[pp.~18--19]{D}.
In \cite{DK} the estimate on the cone precedes the estimate
on all of $G_r$ in (3.14). In \cite{D} we can take all the signs
positive to test the asserted bound for signed sums.

For both examples $\nn{A_{r,N}}_{G_r\to G_r}\le1/2$ by \eqref{half},
and $A_{r,N}$ has finitely many nonzero columns, all finitely supported.
Thus $U=I-A_{r,N}$ has a positive inverse on $G_r$ with $U^{-1}\ge I$.
For $z\in G_\infty$ we have $U^{-1}z=z+A_{r,N}U^{-1}z\in G_\infty$.
Consequently $K_{r,N}\cap G_\infty$ contains a strictly positive
element. Its real span consists of all real sequences in $G_\infty$,
by applying $U^{-1}$ to the positive and negative parts of $Uz$ for
real $z$. Its complex span is the full complex space. The cones are
closed under minima by positivity of $A_{r,N}$.

\subsection{A calculation on a plane}
In both examples $F$ is supported on successive triples $i<j<l$,
and its restriction to each triple is a plane $W=\spn\{g,h\}$ with
$g,h\in P(c_{00})$. The weight $B$ is strictly increasing.
Both completions are the corresponding orthogonal sums of these planes.
For $z=f_\nu$,
\[
 \ip{z}{v}_{H_\infty}=\nn{z}_\infty^2\ip{z}{v}_{H_1}
                        \qquad (v\in F_\infty)
\]
by expansion in the common basis. For every nonzero block component
$v$ of $z$, this implies $B_i\le\nn{v}_\infty/\nn{v}_1=\nn{z}_\infty
\le B_l$. These intervals are disjoint. Thus each $f_\nu$ lies in one
plane and exactly two vectors belong to each plane.

Let $G,K$ be the Gram matrices of the two norms on $(g,h)$ in that
order. The common directions diagonalize $M=K^{-1}G$. If $M_{ab}\ne0$
with $a\ne b$, the eigenvalues $\lambda_+>\lambda_->0$ are distinct
since $M$ is similar to a positive definite symmetric matrix.
The spectral projections onto the two eigenlines are
\[
 D_+=\frac{M-\lambda_- I}{\lambda_+-\lambda_-},\qquad D_-=I-D_+.
\]
From the first occurrence of this plane in any ordering until
just before the second, the restriction of $P_n$ to the triple
is $D_+P$ or $D_-P$. Vectors from other planes make no contribution. In particular
\begin{equation}\label{twobytwo}
 |(D_\pm)_{ab}|=\frac{|M_{ab}|}{\lambda_+-\lambda_-}
                   \ge\frac{|M_{ab}|}{\tr M}\quad(a\ne b).
\end{equation}
The estimate is independent of the order of the two directions.
\subsection{The example in class \texorpdfstring{$(d_1)$}{(d1)}}

\begin{proposition}\label{counter1}
There is a positive continuous projection on $s$ for which
\eqref{want1} fails at every $r\ge2$, although both endpoint bounds hold.
For the scale below and every choice in \eqref{weightB}, no ordering
of a common orthogonal basis gives a basis of the range.
\end{proposition}
\begin{proof}
Put $w_i=i+1$, $q_u(x)=\sup_i w_i^u|x_i|$, and
\[
 t_1=0,\qquad t_{k+1}=(t_k+3)^2,\qquad a_k(i)=w_i^{t_k}.
\]
This regular scale defines $s$. We have $a_k^2\le a_{k+1}$ and
$L_k\le\sum_{d\ge2}d^{-9}<1$.
List integers $m\ge2$ so that each occurs infinitely often. For each
occurrence choose an integer $R\ge2$ giving a new successive triple
\[
 i=R-1,\qquad j=R^m-1,\qquad l=R^{2m}-1,\qquad
 \eta=R^{-2m^2}=w_l^{-m}.
\]
Define
\[
 Pe_i=g=e_i+\eta e_l,\qquad Pe_j=h=e_j+\eta e_l,\qquad Pe_l=0,
\]
with zero columns elsewhere. This is a projection. For integer $u\ge1$,
$2m(u-m)\le u^2/2$ gives $q_u(Px)\le2q_{u^2}(x)$.
Consequently
\[
 \nn{Px}_k\le\bigg(\sum_{d\ge2}d^{-6}\bigg)^{1/2}q_{t_k+3}(Px)
 \le2\sqrt{7/320}\,|x|_{k+1}<\tfrac12|x|_{k+1}.
\]
Here the sum is at most $2^{-6}+\int_2^\infty t^{-6}\,dt$.

This projection also illustrates the restriction in \cite[p.~1309]{K01}.
In the usual grading of $s$ no fixed $b,d\in\N$ give
$q_u(Px)\le C_u q_{bu+d}(x)$ for all $u$. Indeed, take $m$ with
$2m^2>2bm+d$. Along the triples for this $m$,
$q_{2m}(Pe_i)\ge\eta w_l^{2m}=R^{2m^2}$, whereas
$q_{2bm+d}(e_i)=R^{2bm+d}$. The same test works with the weighted
Hilbert norms. This observation concerns the given projection.

\step{Auxiliary weights and endpoints}
The weights used in \cite[pp.~1474--1476]{DK} and \cite[pp.~2--3]{V}
are covered by \eqref{weightB}. Indeed, put $b_i=a_i(i)$.
For $i>k$, $a_k(i)/b_i\le a_k(i)/a_{k+1}(i)$, so there are
nondecreasing $D_k\ge1$ with $\nn{x}_k\le D_k|x|_b$.
For \cite[(3.9)]{DK} take $D(k)=D_{k+1}$, so that one can use
$\delta_k^2=2^{-k}/D_{k+2}^2$. The choice
$0<\delta_k\le2^{-k}/D_{k+2}$ in \cite{V} works as well.
For these two choices, \eqref{half} and summation give
$P(c_0(b))\subset H_\infty$, so we can take $L=P(c_0(b))$.
For an arbitrary $B$ as in \eqref{weightB} we can always take $L=P(c_{00})$
in this example.

The constant in \cite[(3.10)]{DK} must be allowed to depend on $r$,
as in \cite[(3)]{V}. Indeed, at a fixed preserved coordinate $i$,
testing on $e_i$ with constant one would give
$B_i(i+1)^{t_{r+1}-t_r}\le b_i$ for all $r$, which is impossible.
For fixed $r$ and the two choices above, the required bound
$\nn{J_rPx}_\infty\le C_r|x|_b$ follows from \eqref{half},
$J_ra_k\le a_{\max\{k+1,r+1\}}$ and
$\sum_k\delta_k^2D_{k+2}^2<\infty$.

For $x\ge0$, let $v=J'_rD_Nx$. Orthogonality in the two completions gives
\[
 |P_nv|_1\le\nn{Pv}_1\le\tfrac12 |x|_1,\qquad
 |P_nv|_\infty\le\nn{Pv}_\infty\le L_r|J_rPv|_\infty.
\]
The last step bounds the weighted $\ell_2$ norm by the weighted
$\ell_1$ norm and factors out $a_r/a_{r+1}$. On $K_{r,N}$ the last
expression is at most $L_r|x|_\infty$. Even full-space interpolation
holds for $(G_1,G_\infty,G_r)$. Indeed, dropping $k<r$ in
\eqref{weightB} gives a comparable weight $B^{[r]}$ with
$B^{[r]}/a_r$ nondecreasing. Thus
$a_r(u)/a_r(v)\bnd\max\{1,B_u/B_v\}$, by distinguishing $u<v$ and
$u\ge v$. Multiplication by the absolute matrix entries and summation
along each row gives the assertion.

\step{The first direction in a plane}
The weight $B$ is strictly increasing. At fixed $m$,
$\eta B_l/B_j\to\infty$ as $R\to\infty$. In fact, for any $d>2m$
the terms with $t_k\ge d$ contribute at least half of $B_j^2$ for large
$R$, since a higher power dominates the finitely many smaller ones.
Thus $\eta B_l/B_j\ge R^{md-2m^2}/\sqrt2$.
Writing $\mathbf u=(1,1)^{\mathsf T}$ we have
\[
 G=I+\eta^2\mathbf u\mathbf u^{\mathsf T},\qquad
 K=\diag(B_i^2,B_j^2)+\eta^2B_l^2\mathbf u\mathbf u^{\mathsf T}.
\]
If $n$ is the position of the first vector of this plane,
\eqref{twobytwo} with $(a,b)=(2,1)$ yields
\begin{equation}\label{bad1}
 |(P_ne_i)_j|\ge
 \frac{\eta^2(B_l^2-B_i^2)}
 {(1+\eta^2)(B_i^2+B_j^2)+2\eta^2B_l^2}\ge\tfrac14
\end{equation}
eventually, since the fraction tends to $1/2$.

\step{Failure on the actual cone}
Fix $r\ge2$ and choose an integer $m$ with $(m-1)t_r>t_{r+2}$.
Use successive triples for this fixed $m$. Take $N=i$ and
\[
 x=e_i+\theta e_l,\qquad
 \theta=\frac{\eta a_{r+1}(l)}{a_r(l)a_{r+2}(i)}.
\]
Then $A_{r,i}x=a_{r+1}(i)e_i/(a_r(i)a_{r+2}(i))+\theta e_l\le x$.
By \eqref{half} at level $r+1$, $\theta a_r(l)\le1/2$, so
$|x|_r=a_r(i)$. Thus \eqref{bad1} yields
\[
 \frac{|S_{n,r,i}x|_r}{|x|_r}
 \ge \frac{a_r(j)}{4a_{r+2}(i)a_r(i)}
 =\tfrac14 R^{(m-1)t_r-t_{r+2}}\longrightarrow\infty .
\]
Thus the inequality immediately following the interpolation step
on p.~6 of \cite{V} fails already for a positive projection on $s$.
The same vectors contradict both the cone estimate in \cite{DK}
and its full-space consequence (3.14).

\step{Positive operators on the same cones}
The estimate in \cite[(1), p.~92]{DK22} also fails for the cones
$K_{r,N}$ in \eqref{conespecific}. Fix $r\ge2$ and take the entrywise
modulus $T_{n,N}=|S_{n,r,N}|$. Each row of $S_{n,r,N}$ has at most
two nonzero entries, since the partial sums act on separate planes
and $Pe_l=0$ on each triple. For $y\ge0$ and any $z=y_k e_k$, the
endpoint estimates above give
\[
 |S_{n,r,N}z|_1\le\tfrac12 |y|_1,\qquad
 |S_{n,r,N}z|_\infty\le L_r|A_{r,N}z|_\infty
                       \le L_r|y|_\infty ,
\]
where the last inequality uses $0\le A_{r,N}z\le A_{r,N}y\le y$
for $y\in K_{r,N}$. This step does not require $z\in K_{r,N}$.
Summing at most two terms in each row gives endpoint constants
$1$ and $2L_r$ for $T_{n,N}$ on the same cone, independently of $n,N$.
Yet $T_{n,i}x\ge |S_{n,r,i}x|$ coordinatewise for the test vector
above. Thus the uniform estimate fails for positive operators even
though $K_{r,N}\cap G_\infty$ spans $G_\infty$ over $\R$.

\step{Failure of convergence}
For each $m$ choose one block satisfying \eqref{bad1}, with $R_m$
and the first positions $n_m$ strictly increasing. Then
$y=\sum_{m\ge2}R_m^{-m}g_m$ belongs to $F$, since
$q_u(R_m^{-m}g_m)\le2^{u-m}$ for $m>u$. Yet $y_{j_m}=0$ and
$q_1(P_{n_m}y-y)\ge1/4$. Convergence in $E$ would imply convergence
in $H_1$, where the coefficients are uniquely determined. Thus no
ordering of this system is a basis.
\end{proof}

\subsection{The example in class \texorpdfstring{$(d_2)$}{(d2)}}\label{domain}

There is a domain issue on p.~16 of \cite{D}. The subspace used
there is $L=P(G_\infty)$. If $P(G_\infty)\subset H_\infty$, the closed
graph theorem gives a bounded map $P:G_\infty\to H_\infty$, since
both spaces embed continuously in $E$. For the orthonormal basis
$u_j=e_j/B_j$ of $H_\infty$, averaging over independent signs gives
\[
 \sum_{j=1}^N\nn{Pu_j}_\infty^2
 =\mathbb E\nn{\sum_{j=1}^N\varepsilon_jPu_j}_\infty^2
 \le\nn{P:G_\infty\to H_\infty}^2 .
\]
The restriction to $H_\infty$ would be a compact projection and
therefore of finite rank. Density of $P(c_{00})$ in $F$ would give
$\dim F<\infty$. Formula (2.7) of \cite{D} suggests the correction
$L=P(G_{\infty,0})$. The following example incorporates that correction.

There is a separate issue after \cite[(2.10)]{D}. Orthogonality in
$H_1$ and $H_\infty$ alone does not give the asserted bound for signed
partial sums in the intermediate norm of $H_r$ from a bound for $P$
in that norm. We verify the endpoint estimates directly on the blocks.

\begin{proposition}\label{counter2}
There is a regular nuclear space of class $\dII$ with a positive
continuous projection for which \eqref{want2} holds at $r=2$ and
fails at every $r\ge3$, although both endpoint bounds hold.
For the indicated scale no ordering of any common orthogonal basis
obtained from \eqref{weightB} is a basis of the range.
\end{proposition}
\begin{proof}
Let
\[
 \alpha_k=\frac23+\frac{1}{3\cdot4^{k-1}},\qquad
 w_k(n)=\exp(n-n^{\alpha_k}),\qquad a_k=C_k w_k,\qquad C_1=1 .
\]
The constants $C_k\ge1$ will be nondecreasing. We have $\alpha_1=1$,
$\alpha_2=3/4$, $\alpha_k\downarrow2/3$. The differences
$n^{\alpha_k}-n^{\alpha_{k+1}}$ increase and eventually dominate
$n^{\alpha_k}/2$. Thus the ratios $w_k/w_{k+1}$ decrease and are
summable. Take successive triples, for integers $R\ge8$ tending to
infinity,
\[
 i=R^4,\qquad j=4R^4,\qquad l=R^5,\qquad
 c=\exp(i),\quad d=\exp(l-3i).
\]
Set $Pe_i=0$, $Pe_j=g=e_j+ce_i$, $Pe_l=h=e_l+de_i$, with all
other columns zero. This defines a positive projection since the
coordinates $j,l$ are preserved. We have $d/c=\exp(l-j)$ and
\[
 \frac{cw_k(i)}{w_{k+1}(j)}\le \exp(-2i+j^{3/4})\le\e^{-i},
 \qquad
 \frac{dw_k(i)}{w_{k+1}(l)}\le \exp(-2i+l^{3/4})\le\e^{-i}.
\]
Choose $C_{k+1}\ge C_k$ recursively so that
\begin{align*}
 C_{k+1}&\ge 2 C_k
 \left(\sum_n(w_k(n)/w_{k+1}(n))^2+4\sum_n\e^{-2n}\right)^{1/2},\\
 C_{k+1}^2&\ge C_k\sup_n\exp(2n^{\alpha_{k+1}}-n^{\alpha_k}).
\end{align*}
The supremum is finite. The first inequality gives \eqref{half},
and the second gives $a_k a_q\le C_q a_{k+1}^2$ for all $k,q$.

\step{The endpoint estimates}
In \cite[(2.6)--(2.8)]{D} we can thus take $c(k,q)=C_q$,
$\gamma_k=2^{-k}/C_k$ and $b=\sum_k\gamma_k a_k$.
Then $G_{\infty,0}=c_0(b^2)$, $a_k b\bnd a_{k+1}^2$,
and $b\ge\gamma_{k+1}a_{k+1}$, $b\ge\gamma_1$. Hence
$\nn{Px}_k\le D(k)|x|_{b^2}$ for nondecreasing $D(k)\ge1$.
Taking $\delta_k^2=\min\{\gamma_k^2,2^{-k}/D(k)^2\}$ ensures
$B\le b$ and $P(G_{\infty,0})\subset H_\infty$.
For any positive choice in \eqref{weightB}, the weight $B$ increases
strictly and for fixed $u$
\begin{equation}\label{twoB}
    \delta_u C_u\exp(n-n^{\alpha_u})\le B_n\le B_1\e^n,
    \qquad B_1^2=\sum_k\delta_k^2C_k^2 .
\end{equation}
By \eqref{twoB} with $u=2$, $cB_i/B_j$ and $dB_i/B_l$ are bounded.
Thus on each triple $P$ has $H_\infty$ norm at most a common $M_0$.
The signed partial sums on the plane are contractions in $H_\infty$.
The $H_\infty$ norm of the restriction of $x$ to a triple is at most
$\sqrt3|x|_\infty$. Consequently
\[
 |P_{n,\sigma}x|_\infty\le\sqrt3 M_0|x|_\infty,\qquad
 \nn{P_{n,\sigma}x}_r\le
 \sqrt3M_0\left(\sum_i a_r(i)^2/B_i^2\right)^{1/2}|x|_\infty .
\]
The series converges by \eqref{half}. This proves the strong endpoint
bound also after composition with $J'_rD_N$. For $x\ge0$ put
$v=J'_rD_Nx$. At the weak endpoint we have
\[
 |P_{n,\sigma}v|_1\le\nn{Pv}_1\le L_r|J_rPv|_1
             \le L_r|x|_1\qquad(x\in K_{r,N}).
\]
The full triples interpolate for every $B$ in \eqref{weightB}.
Indeed, \eqref{twoB} and the second condition on $C_r$ give
$a_{r-1}(n)B_n\le B_1 a_r(n)^2$. Thus for $m>n$, regularity gives
\[
 \frac{a_{r-1}(m)}{a_r(m)}\le\frac{a_{r-1}(n)}{a_r(n)}
         \bnd \frac{a_r(n)}{B_n}.
\]
For $m\le n$, $a_{r-1}(m)\le a_r(n)$. Summing rows as before
gives the bound from $G_r$ to $G_{r-1}$ for operators bounded from
$G_1$ to $G_1$ and from $G_\infty$ to $G_r$.

\step{The matrix coefficient}
For $\mathbf v=(c,d)^{\mathsf T}$ the two matrices are
$G=I+\mathbf v\mathbf v^{\mathsf T}$ and
$K=\diag(B_j^2,B_l^2)+B_i^2\mathbf v\mathbf v^{\mathsf T}$. Thus
\begin{align*}
  (\det K)M_{12}&=cd(B_l^2-B_i^2),\\
  (\det K)\tr M&=(1+c^2)B_l^2+(1+d^2)B_j^2+(c^2+d^2)B_i^2 .
\end{align*}
Here $M$ denotes $K^{-1}G$. Since $B_i/B_l\to0$, $d\ge c\ge1$,
the numerator in \eqref{twobytwo} after multiplication by $\det K$
is at least $cd B_l^2/2$ eventually. The denominator is at most
$6\max\{c^2B_l^2,d^2B_j^2\}$. At the first position $n$ of this plane,
for every fixed $u$, \eqref{twoB} now gives
\begin{equation}\label{bad2}
 |(P_ne_l)_j|\ge\frac1{12}\min\left\{\frac dc,
                    \frac cd\frac{B_l^2}{B_j^2}\right\}
    \ge k_u\exp(l-j-2l^{\alpha_u})
\end{equation}
with $k_u>0$ independent of the block.

\step{The cone and the basis}
For $r=2$ the weak endpoint bound gives
$|S_{n,2,N}x|_1\le L_2 |x|_1\le L_2|x|_2$ on the cone.
Fix $r\ge3$, set $N=l$ and take
\[
 x=e_l+\theta e_i,\qquad
 \theta=d\,\frac{a_{r+1}(i)}{a_r(i)}
               \frac{a_r(l)}{a_{r+2}(l)}.
\]
Then $A_{r,l}x=\theta e_i+(a_{r+1}(l)/a_{r+2}(l))e_l\le x$.
By \eqref{half}, $\theta a_r(i)\le a_r(l)/2$, hence $|x|_r=a_r(l)$.
Since $Pe_i=0$, \eqref{bad2} with $u=r+3$ yields
\begin{align*}
 \frac{|S_{n,r,l}x|_{r-1}}{|x|_r}
 &\ge\frac{a_{r-1}(j)|(P_ne_l)_j|}{a_{r+2}(l)}\\
 &\ge k_{r+3}\frac{C_{r-1}}{C_{r+2}}
 \exp\big(l^{\alpha_{r+2}}-j^{\alpha_{r-1}}-2l^{\alpha_{r+3}}\big)
 \longrightarrow\infty .
\end{align*}
Indeed $5\alpha_{r+2}>5\alpha_{r+3}>10/3>4\alpha_{r-1}$.
The version using Hilbert norms on p.~19 of \cite{D} fails too,
since $\nn{x}_r\le\sqrt2|x|_r$.

More generally, with $u=t+1$ in \eqref{bad2}, for every fixed $t$
\[
 \frac{a_2(j)|(P_ne_l)_j|}{a_t(l)}
 \ge k_{t+1}\frac{C_2}{C_t}
       \exp(l^{\alpha_t}-j^{3/4}-2l^{\alpha_{t+1}})\longrightarrow\infty .
\]
If the system were a basis, its partial sums on $F$, composed with
$P$, would be equicontinuous on $E$ by the uniform boundedness
principle. They must equal $P_n$ by uniqueness in $H_1$.
The last display on $e_l$ rules this out. Here $5\alpha_{t+1}>10/3$
and $j^{3/4}=O(R^3)$, so the divergence holds for each $t\ge1$.
\end{proof}

In both examples the successive pairs $g,h$ themselves form an
absolute basis of $F$. Apply $P$ to the absolutely convergent canonical
expansion of $y=Py$ and discard zero columns. The preserved coordinates
give uniqueness. The failure concerns the common orthogonal system
for a fixed scale, including every admissible choice of the positive
coefficients in \eqref{weightB}. No assertion about all equivalent
representations of the space is needed.

The proposed application in \cite[p.~94]{DK22} requires equicontinuity
of the partial sums $P_n$. In their definition we read the upper
summation limit as $n$ in place of the printed $\infty$. The interpolation theorem invoked there
uses a single cone at both endpoints, whereas (3) and (4) there
involve two cones. The paper gives no passage to a suitable common
cone. Moreover, the final estimate as printed contains no partial-sum
index $n$. Proposition~\ref{counter1} shows that the required
equicontinuity can fail even for a positive projection on $s$.

Kaplitskii \cite[pp.~140 and~143]{K25} showed that on a nuclear
K\"othe space a projection can be conjugated so that finitely supported
vectors are dense in its range. His construction gives the same
property for the kernel. Both examples above already have this
property. For $R=P$ and $R=I-P$ we have
$R(E)\cap c_{00}=R(c_{00})$, which is dense in $R(E)$. Even the
individual common orthogonal vectors are supported on triples.
Thus this density does not supply the missing uniform bounds.

\section{Hilbert space models and spectral cuts}\label{normal}

We return to an arbitrary continuous projection $P$ as in
Theorem~\ref{main}. In class $\dI$ take $p$ from \eqref{def1}.
In class $\dII$ set $p=1$. Begin at row $p$. Divide the remaining rows by $a_p$ and multiply
the coordinates of vectors by $a_p$. Conjugate $P$ accordingly.
On passing to a cofinal subsequence and renumbering we have
\begin{equation}\label{norma}
 1=a_1\le a_2\le\cdots,\qquad
 a_{r+1}/a_r\ \text{nondecreasing},\qquad
 \sum_i a_r(i)/a_{r+1}(i)<\infty .
\end{equation}
Indeed, ratios of successive selected weights are products of the old
ratios. In particular each $a_r$ is nondecreasing. The inequalities
\[
 |x|_{a_r}\le\nn{x}_{a_r}\le\sum_i |x_i|a_r(i)
 \le |x|_{a_{r+1}}\sum_i a_r(i)/a_{r+1}(i)
\]
identify $E$ with $\bigcap_r H(a_r)$ topologically. We repeatedly
use the following two observations. If $\nn{Te_i}_v\bnd a_r(i)$,
then $\nn{Tx}_v\bnd\nn{x}_{a_{r+1}}$ on $c_{00}$, by summing
columns. Also, Cauchy--Schwarz gives
\begin{equation}\label{inter}
       v^2\le Cw\quad\Longrightarrow\quad
       \nn{x}_v^2\le C\nn{x}\,\nn{x}_w .
\end{equation}

\begin{lemma}\label{weights}
In class $\dII$ there are positive weights $b,\beta$ such that
\begin{equation}\label{aux}
 a_r\bnd\beta\le b,\qquad
 \forall r\ \exists s>r\quad b a_r\bnd a_s^2,\qquad
 \nn{Px}_\beta\bnd\nn{x}_b\quad(x\in H(b)).
\end{equation}
For $w_r=\beta/a_r$ we have
\begin{equation}\label{almost}
 \inf_i w_r(i)>0,\quad
 \sup_{i\le j}w_r(i)/w_r(j)<\infty,\quad
 \sum_i w_r(i)^{-1}<\infty,\quad
 \forall r\ \exists s>r\quad w_s^2\bnd w_r .
\end{equation}
\end{lemma}
\begin{proof}
Choose $s(r)>r$ in \eqref{def2}, and $C_{rt}\ge1$ with
$a_r a_t\le C_{rt} a_{s(r)}^2$. Put
\[
 c_t=\frac{2^{-t}}{1+\sum_{r\le t}C_{rt}},\qquad b=\sum_t c_t a_t.
\]
For each $r$, $\sum_t c_t C_{rt}<\infty$, proving the middle assertion
of \eqref{aux} and finiteness of $b$. The construction of $b$
so far uses only \eqref{def2}. In particular $a_t\le c_t^{-1}b$
for every $t$.

We have $H(b)\hookrightarrow E$,
so there are $M_k$ such that $\nn{Px}_{a_k}\le M_k\nn{x}_b$ there.
Choose $0<d_k\le\min(c_k,2^{-k}/(1+M_k))$ and put
$\beta=\sum_k d_k a_k$. The triangle inequality for finite sums and
passage to the limit give the last assertion of \eqref{aux}.
In $\beta/a_r$ the tail starting at $r$ is nondecreasing and at
least $d_r$, and the remaining sum is bounded by $\sum_{k<r}d_k$.
The summability follows from $\beta\ge d_{r+1}a_{r+1}$ and
\eqref{norma}. Finally, $\beta a_r\bnd a_{s(r)}^2$ gives the square
inequality.
\end{proof}

\begin{lemma}\label{ortho}
There is an isomorphism $U:E\to X$ and an orthogonal projection
$Q$ on $H$ with the following properties.
\begin{enumerate}
\item[\rm (i)] In class $\dI$, $X=E\subset H$ and $UPU^{-1}=Q|_X$.
\item[\rm (ii)] In class $\dII$, $H\subset X=\bigcap_r H(1/w_r)$
and $UPU^{-1}$ is the continuous extension of $Q$ to $X$.
\end{enumerate}
Both inclusions are continuous with dense range.
\end{lemma}
\begin{proof}
In the first case give $E$ the Hilbert norm
\[
 g(x)^2=\nn{Px}^2+\nn{(I-P)x}^2,\qquad
 \nn{x}/\sqrt2\le g(x)\le C\nn{x}_{a_q}.
\]
In its completion $P$ is orthogonal. Apply Gram--Schmidt to the unit
vectors in their natural order. The coefficient isometry $U$ onto $H$
and its inverse preserve each initial coordinate span, whence
\[
 \nn{Ue_i}_{a_r}\le C a_r(i)a_q(i),\qquad
 \nn{U^{-1}e_i}_{a_r}\le\sqrt2 a_r(i).
\]
Since $a_r a_q\le a_{\max(r,q)}^2\bnd a_s$ for some $s$, summing
columns and using density gives inverse automorphisms of $E$. The
extension of $U$ agrees on $E$ with the isometry by the bound on $g$.
For infinite type power series spaces compare \cite[Theorem 7.2]{V0}.

For the second case let $b,\beta$ be as in Lemma~\ref{weights}. Put
\[
 \HH=\{x\in H(\beta): Px\in H(\beta)\},\qquad
 g(x)^2=\nn{Px}_\beta^2+\nn{(I-P)x}_\beta^2 .
\]
This is a Hilbert space. Indeed the graph is closed since $H(\beta)$
embeds into $E$, and $g$ is equivalent to the graph norm.
Now $H(b)\subset\HH$, $g(x)\bnd\nn{x}_b$ there,
$\nn{x}_\beta\le\sqrt2g(x)$ on $\HH$, and $P$ is orthogonal for $g$.

Let $Z_i=\{x\in\HH:x_1=\cdots=x_{i-1}=0\}$. Since $e_i\in\HH$,
$Z_i\ominus Z_{i+1}$ is one-dimensional. Choose a unit vector $z_i$
in it. These vectors form an orthonormal basis since $\bigcap_i Z_i=0$.
The coefficient isometry $U:\HH\to H$ and its inverse now preserve
tails. Hence \eqref{almost} gives
\[
 \nn{Ue_i}_{1/w_r}\bnd b(i)/w_r(i)\bnd a_s(i),\qquad
 \nn{z_i}_{a_r}\bnd1/w_r(i).
\]
In the first estimate use $b a_r\bnd a_s^2$ and $a_s\bnd\beta$,
and in the second use $\nn{z_i}_\beta\le\sqrt2$ and the support of $z_i$.
Summing columns gives continuous maps $E\to X$ and $X\to E$,
since $\sum_i w_{r+1}(i)/w_r(i)<\infty$.

For $x\in\HH$, $x-D_nx\in Z_{n+1}$, so $D_nUx=D_nUD_nx$.
This proves agreement of the extension with the isometry on $\HH$
without any density assumption in the graph norm. The inverse map
agrees with synthesis on $H$ by the continuous inclusions
$\HH\hookrightarrow E$ and $H\hookrightarrow X$. The two compositions
are identities on the dense subspaces $\HH$ of $E$ and $H$ of $X$.
Transporting $P$ by the isometry proves (ii).
\end{proof}

We use $Q$ also for the induced operator on $X$. In case (i) we can
pass to a further subsequence so that
\begin{equation}\label{d1scale}
 a_r^2\bnd a_{r+1},\qquad
 \nn{Qx}_{a_r}\bnd\nn{x}_{a_{r+1}},\qquad a_2(n)\gtrsim n .
\end{equation}
The last bound follows from monotonicity and $\sum_n1/a_2(n)<\infty$.
In case (ii) replace $w_r(i)$ by $\max(1,\max_{j\le i}w_r(j))$.
By \eqref{almost} these weights are equivalent to the old ones, are
nondecreasing in $i$ and nonincreasing in $r$. After taking a
subsequence we have
\begin{equation}\label{d2scale}
 w_{r+1}^2\bnd w_r,\quad \nn{Qx}_{w_{r+1}}\bnd\nn{x}_{w_r},\quad
 \sum_i\left(\frac1{w_r(i)}+\frac{w_{r+1}(i)}{w_r(i)}\right)<\infty .
\end{equation}
Indeed the operator bound follows by duality from continuity in the
reciprocal norms and self-adjointness on $H$. This argument works
uniformly for equicontinuous families of orthogonal projections.

\subsection{Two elementary spectral estimates}
Write $\amp{T}{v}$ for the norm of $T:H\to H(v)$ and $\nn{T}$ for
its norm on $H$. We use the weighted bound only when it is finite.
For a self-adjoint contraction $G$ on $H$,
\begin{equation}\label{round}
 \amp{\cut(G)-G}{v}\le 2\amp{G^2-G}{v}.
\end{equation}
Indeed the quotient of $\cut(t)-t$ by $t^2-t$, assigned value zero
at $0,1$, has modulus at most two on $[-1,1]$. Its functional calculus
factor is placed on the right of $G^2-G$. Equality holds for
$G=I/2$ and $v=1$.

For an orthogonal projection $S$ and $1/3\le\theta\le2/3$, define
\begin{equation}\label{cuts}
 L_n(S)=\one_{[\theta,1]}(SD_nS),\qquad R_n(S)=S-L_n(S).
\end{equation}
The threshold may depend on $n$. On $SH$ the operator $SD_{>n}S$
equals $I_{SH}-SD_nS$, so $R_n$ is its spectral projection above
$1-\theta$, excluding the endpoint. Inverting the compressed
operators on the selected subspaces gives
\begin{equation}\label{fact}
 L_n=SD_n B_n,\qquad R_n=SD_{>n} C_n,\qquad
 \nn{B_n},\nn{C_n}\le3.
\end{equation}
For example, $B_n=S\,h(SD_nS)$ with $h(t)=\one_{[\theta,1]}(t)/t$
and $h(0)=0$. Taking adjoints as necessary yields
\begin{align}
 \amp{L_n}{v}&\le3\amp{SD_n}{v},&
 \nn{R_n x}&\le3\nn{D_{>n}Sx},\label{single}\\
 \nn{L_nR_m}&\le9\nn{D_n SD_{>m}} &&(n\le m).\label{cross}
\end{align}
Thus $L_n\to S$ strongly. We do not assume $L_n\le L_{n+1}$.
These arguments also apply to any interval of coordinates, with
all the coordinate projections restricted to that interval.
\section{Approximation in class \texorpdfstring{$(d_1)$}{(d1)}}\label{approx}

Throughout this section and the next, use \eqref{d1scale}, $X=E$,
and $\smo{T}{r}=\amp{T}{a_r}$. A nondecreasing function
$f:\N\to\N$ will be called admissible if $f(i)\ge i$ and
\begin{equation}\label{admiss}
              \forall r\ \exists h\qquad a_r(f(i))\bnd a_h(i)
              \quad(i\ge1).
\end{equation}
Finite maxima and compositions preserve this property. Superscripts
on such functions denote iteration. We say that a matrix is supported
in the band of $f$ if
\begin{equation}\label{band}
       t_{ij}\ne0\quad\Longrightarrow\quad i\le f(j),\quad j\le f(i).
\end{equation}
A bounded operator on $H$ supported in an admissible band acts
continuously on $X$. Indeed $\nn{Te_i}_{a_r}\le\nn{T}a_r(f(i))$,
and one sums columns. The conclusion is uniform for a norm bounded
family in a common band. We make no assumption that $i\mapsto i+1$
is admissible.

\begin{lemma}\label{bandlemma}
Given $t\ge2$ and an integer $p\ge1$, there is an admissible $f$ with
\[
           \nn{D_{>f(n)}QD_n}\bnd a_t(f(n))^{-p}\qquad(n\ge1).
\]
\end{lemma}
\begin{proof}
Choose $b$ with $a_b(i)\gtrsim i^2 a_t(i)^p$ using \eqref{d1scale}.
Let $f(n)$ be the maximum of $n$ and all $j>n$ with
$|q_{ji}|>1/a_b(j)$ for some $i\le n$, where $(q_{ji})$ is the
matrix of $Q$. For such a pair and any $r$, take $v$ with
$a_r a_b\bnd a_v$. Then
\[
 a_r(j)\bnd a_v(j)|q_{ji}|\le\nn{Qe_i}_{a_v}\bnd a_{v+1}(n).
\]
Taking $r=2$ proves finiteness of the maximum. All $r$ together
give \eqref{admiss}, and $f$ is nondecreasing by construction.
For $m=f(n)$ the squared Hilbert--Schmidt norm of the discarded
corner is bounded by
\[
         n\sum_{j>m}a_b(j)^{-2}\bnd n m^{-3}a_t(m)^{-2p} .
\]
This proves the assertion.
\end{proof}

\begin{proposition}\label{approxlemma}
For every $s\ge2$ and $\epsilon>0$ there is an orthogonal projection
$A$ supported in an admissible band with $\smo{A-Q}{s}<\epsilon$.
Moreover, $AH$ has an orthonormal basis in finite groups supported
on intervals $[l,u]$ satisfying $u\le g(l)$ for one admissible $g$.
Each coordinate belongs to at most two such intervals.
\end{proposition}
\begin{proof}
\step{An almost reducing projection}
Take $r=s+1$, $t=r+2$, and choose $f$ from Lemma~\ref{bandlemma}
with $p=12$. For large $n$ put $m=f(n)$, $b=a_t(m)$,
$D=D_n$, $F=D_{>m}$ and $B=I-D-F$. We first use a small threshold
$\delta=b^{-12}$ in place of the thresholds in \eqref{cuts}. Put
\[
 L=\one_{[\delta,1]}(QDQ),\qquad R=Q-L .
\]
Then
\begin{equation}\label{sep}
        \nn{DR}\le b^{-6},\qquad
        \nn{FL}\le b^{6}\nn{FQD}\bnd b^{-6}.
\end{equation}
Indeed $RDR\le\delta R$. For $x\in LH$ and
$C=QDQ|_{LH}$, the vector $y=DQC^{-1}x$ satisfies
$QDy=x$ and $\nn{y}^2=\ip{C^{-1}x}{x}\le\delta^{-1}\nn{x}^2$.
This proves the second bound, also valid when $L=0$.

Since $LR=0$, \eqref{sep} implies $\nn{LBR}\bnd b^{-6}$.
Let $Z$ be the projection in $BH$ onto the left singular vectors of
$BL$ with singular values at least $b^{-3}$. Then
\[
        \nn{(B-Z)L}\le b^{-3},\qquad
        \nn{ZR}\le b^3\nn{LBR}\bnd b^{-3}.
\]
For the latter use $(BL)(BL)^*\ge b^{-6}Z$ on $Rx$. Thus
$E(n)=D+Z$ satisfies
\[
 D_n\le E(n)\le D_m,\qquad
 \nn{(I-E(n))L}+\nn{E(n)R}\bnd b^{-3}.
\]
In particular
\begin{equation}\label{reduce}
                  \nn{(I-E(n))QE(n)}\bnd b^{-3}.
\end{equation}
When $m=n$ we simply have $Z=0$.

\step{Simultaneous cuts}
Set $E_0=0$, $n_0=0$. Starting at a sufficiently large $n_1$, take
\[
 m_j=f(n_j),\qquad n_{j+1}=\max(m_j,n_j+1),\qquad
 E_j=E(n_j),\qquad B_j=E_j-E_{j-1}.
\]
The projections $E_j$ increase strongly to $I$. Each $B_j$ is
supported on $I_j=[n_{j-1}+1,m_j]$. Nonadjacent intervals are
disjoint and $m_j\le f^2(n_{j-1}+1)$ for $j>1$. Thus
$g(i)=\max\{m_1,f^2(i)\}$ works for all the intervals.

\step{Weighted error}
Put $Y_j=(I-E_j)QB_j$ and $b_j=a_t(m_j)$.
By \eqref{reduce}, $\nn{Y_j}=\nn{Y_j^*}\bnd b_j^{-3}$.
Using \eqref{d1scale} and the supports gives
\[
 \smo{Y_j}{r+1}\le\smo{QB_j}{r+1}+\smo{E_jQB_j}{r+1}
          \bnd a_{r+2}(m_j)+a_{r+1}(m_j)\bnd b_j.
\]
By \eqref{inter},
$\smo{Y_j}{r}^2\bnd b_j^{-2}$, and
$\smo{Y_j^*}{r}\le a_r(m_j)\nn{Y_j^*}\bnd b_j^{-2}$.
Since $b_j\ge a_2(n_j)$ and the $n_j$ increase strictly, the sum
of these norms tends to zero as $n_1$ increases, by \eqref{norma}. For the
positive contraction $D'=\sum_j B_jQB_j$ on $H$ we have
\[
                     Q-D'=\sum_j(Y_j+Y_j^*).
\]
Indeed, compression by $B_i$ on the left and $B_k$ on the right
selects $B_iY_kB_k=B_iQB_k$ for $i>k$, the adjoint expression for
$i<k$, and zero for $i=k$.

\step{Correction to a projection}
For $K=D'-Q$ one has
$D'-D'^2=K-QK-KQ-K^2$. By \eqref{d1scale},
$\smo{D'-D'^2}{s}\bnd\smo{K}{s+1}$ when $\nn{K}\le1$.
Now take $A=\cut(D')$ and apply \eqref{round}. The required
accuracy follows by increasing $n_1$. Each $B_j$ reduces $A$.
Choose an orthonormal basis of $AB_jH$ for each $j$. Their supports
give the assertion about the basis and the band condition for $A$.
\end{proof}
\section{Intertwining the approximants}\label{match}

The approximants of Proposition~\ref{approxlemma} may have very
different bands. To control the forward product we need an input
level independent of the band of the next approximant. Put
$\omega_n=1/a_2(n)$. By \eqref{norma}, $\sum_n\omega_n<\infty$.

\begin{lemma}\label{control}
Use the cuts \eqref{cuts}. The following bounds hold uniformly in
$n$ and in the threshold.
\begin{enumerate}
\item[\rm (i)] For a fixed orthogonal projection $A$ acting continuously
on $X$ and any $r$, there is $l\ge r$ with
$\nn{L_n(A)x}_{a_r}\bnd\nn{x}_{a_l}$. The same $l$ works for $I-A$.
\item[\rm (ii)] If $\smo{S-Q}{r+3}\le1$ for an orthogonal projection
$S$, then
\begin{equation}\label{summable}
          \nn{R_n(S)x}_{a_r}\bnd \omega_n\nn{x}_{a_{r+4}}
\end{equation}
with a constant independent of $S$. The same holds for $I-S$.
\end{enumerate}
\end{lemma}
\begin{proof}
For (i) choose $h\ge r+1$ and $l\ge h$ so that
$\nn{Ax}_{a_{r+1}}\bnd\nn{x}_{a_h}$ and
$\nn{Ax}_{a_h}\bnd\nn{x}_{a_l}$. By \eqref{single},
\[
 \smo{L_n(A)}{r+1}\bnd a_h(n),\qquad
 \nn{R_n(A)x}\bnd\nn{x}_{a_l}/a_h(n).
\]
Using $\nn{R_n(A)x}_{a_{r+1}}\bnd\nn{x}_{a_h}+a_h(n)\nn{x}$
in \eqref{inter} gives the required bound first for $R_n$ and
then for $L_n$. Enlarge the levels to cover $I-A$.

For (ii), $\nn{Sx}_{a_j}\bnd\nn{x}_{a_{j+1}}$ for $j\le r+3$
by \eqref{d1scale} and the hypothesis. Thus
\[
 \nn{R_n(S)x}_{a_r}^2\bnd
 \frac{\nn{x}_{a_{r+4}}}{a_{r+3}(n)}
       \big(\nn{x}_{a_{r+2}}+a_{r+2}(n)\nn{x}\big)
 \bnd \omega_n^2\nn{x}_{a_{r+4}}^2,
\]
because $a_{r+3}\gtrsim a_{r+2}^2$ and $a_{r+2}\gtrsim a_2^2$.
The same reasoning applies to $I-S$ relative to $I-Q$.
\end{proof}

\begin{lemma}\label{compare}
Suppose $k\ge2$, $q=k+3$ and $A,B$ are orthogonal projections with
\begin{equation}\label{close}
             \smo{A-Q}{q},\ \smo{B-Q}{q}\le\delta\le1 .
\end{equation}
For each $n$ a common threshold in \eqref{cuts} can be chosen so that
\begin{equation}\label{paired}
          \smo{R_n(A)-R_n(B)}{k}\bnd \omega_n
\end{equation}
uniformly in $A,B$. The complementary projections can be treated
with a separate common threshold.
\end{lemma}
\begin{proof}
For positive contractions $X_0,Y_0$ whose spectra avoid
$(c-g,c+g)$, where $0<g<c<1$, put
$F=\one_{(c,1]}(X_0)$ and $G=\one_{(c,1]}(Y_0)$. We have
\begin{equation}\label{gap}
                   \nn{F-G}\le\nn{X_0-Y_0}/(2g).
\end{equation}
Indeed, writing $Z=F(I-G)$ gives
\[
 \nn{F(X_0-Y_0)(I-G)}
    =\nn{X_0Z-ZY_0(I-G)}
    \ge (c+g)\nn{Z}-(c-g)\nn{Z}.
\]
Interchange $X_0,Y_0$ and use
$\nn{F-G}=\max\{\nn{F(I-G)},\nn{G(I-F)}\}$.
The identity follows by decomposing $F-G=F(I-G)-(I-F)G$ into
terms with orthogonal initial and final spaces. Equality in
\eqref{gap} occurs for the scalars $1/2\pm g$ with $c=1/2$.

We compare the high cuts because the decay
$\nn{D_{>n}(A-B)}\le\smo{A-B}{q}/a_q(n)$ also holds with the
coordinate projection on the right by self-adjointness.
Apply \eqref{gap} to $X_0=AD_{>n}A$, $Y_0=BD_{>n}B$ as follows.
Each has at most $n$ spectral points in $(0,1)$, being the identity
minus an operator of rank at most $n$ on the range of its projection
and zero on the kernel. With $g=1/(12(n+1))$, the intervals of radius
$g$ around all these points have total length less than $1/3$.
Take $c\in[1/3,2/3]$ outside them and $\theta=1-c$. Then
$F=R_n(A)$, $G=R_n(B)$. By self-adjointness and \eqref{close},
\[
 \nn{X_0-Y_0}\le2\nn{D_{>n}(A-B)}\le4\delta/a_q(n).
\]
Also $\smo{F-G}{k+1}\bnd a_{k+2}(n)$, since
$F-G=A-B-L_n(A)+L_n(B)$ and \eqref{single} applies to the low cuts.
By \eqref{gap} and \eqref{inter},
\[
 \smo{F-G}{k}^2\bnd (n+1)\delta\,a_{k+2}(n)/a_q(n)
                       \bnd \delta\,\omega_n^3,
\]
since $a_q\gtrsim a_{k+2}^2$, $a_{k+2}\gtrsim a_2^4$ and
$n+1\bnd a_2(n)$. This proves \eqref{paired} as $\omega_n\le1$.
\end{proof}

\begin{lemma}\label{intertwine}
Under \eqref{close}, suppose $A,B$ are supported in admissible bands
and $0<6\delta<1/2$. There is an invertible $T$ on $H$, inducing
an automorphism of $X$, with
\begin{equation}\label{near}
                    TB=AT,\qquad \smo{T-I}{k}\le6\delta .
\end{equation}
Given $r$ and the index $l$ from Lemma~\ref{control}(i) for $A,r$,
if $\smo{B-Q}{l+3}\le1$, we also have
\begin{equation}\label{lookahead}
                  \nn{Tx}_{a_r}\bnd\nn{x}_{a_{l+4}} .
\end{equation}
The level $l+4$ here depends only on $A,r$ and the fixed scale.
\end{lemma}
\begin{proof}
Take one admissible $f$ for both projections and their complements.
Select the thresholds of Lemma~\ref{compare}. Start at a large $n_1$
and set
\[
             n_{j+1}=\max\{f(n_j),n_j+1\}.
\]
For each of our four projections $S$, the band condition gives
$D_{n_j} S D_{>n_{j+1}}=0$. Hence \eqref{cross} gives
$L_{n_j}(S)R_{n_{j+1}}(S)=0$, so these low cuts increase to $S$.
By \eqref{fact}, $L_n(S)$ has range supported on $i\le f(n)$
and $R_m(S)$ on $f(i)>m$.

Take the successive differences, starting at zero, for $A$ and $I-A$,
and combine the two lists into an orthogonal decomposition $(U_\nu)$
of the identity. Use the same indexing for $(V_\nu)$ from $B$ and
$I-B$. The index $\nu$ records the step $j$ and the choice of the
projection or its complement. At $j>1$ the corresponding terms
are supported in the same interval
\[
 [d,f(n_j)],\qquad d=\min\{i:f(i)>n_{j-1}\}.
\]
Writing $n=n_{j-1}$, the inequality $f(d)\ge n+1$ implies
\begin{equation}\label{threeiter}
       f^2(d)\ge f(n+1)\ge\max\{f(n),n+1\}=n_j,
       \qquad f(n_j)\le f^3(d).
\end{equation}
Thus all the intervals, including the first one, have upper endpoint
at most $g$ of the lower endpoint, with
$g(i)=\max\{f(n_1),f^3(i)\}$ admissible.

Define $T=\sum_\nu U_\nu V_\nu$ strongly on $H$. This is a contraction
by orthogonality and satisfies $TV_\nu=U_\nu T$, hence $TB=AT$.
Within each list the first difference between the two low cuts
is a difference of projections minus a difference of tails. All
subsequent differences use only tails. By \eqref{paired},
\[
 \smo{T-I}{k}\le\sum_\nu\smo{U_\nu-V_\nu}{k}
 \le2\smo{A-B}{k}+C_k\sum_{n\ge n_1} \omega_n\le6\delta
\]
if $n_1$ is large. Thus $T$ is invertible on $H$. Moreover
\[
             T^{-1}=\sum_\nu V_\nu T^{-1} U_\nu
                    \quad\text{strongly on }H.
\]
Every summand in this identity and in the definition of $T$ is
supported on the square of its corresponding interval. By
\eqref{threeiter} both matrices satisfy \eqref{band} with $g$, proving
continuity in both directions on $X$.

To prove \eqref{lookahead}, the norms of $U_\nu$ from level $l$ to
$r$ are uniformly bounded by Lemma~\ref{control}(i). For $j>1$
part (ii) of that lemma gives
\[
 \nn{V_\nu x}_{a_l}\bnd
       (\omega_{n_{j-1}}+\omega_{n_j})\nn{x}_{a_{l+4}} .
\]
The two first terms are bounded using $L_{n_1}(S)=S-R_{n_1}(S)$.
Summation proves the assertion independently of the band of $B$.
\end{proof}

\begin{proposition}\label{exist1}
In class $\dI$, $QX$ has an unconditional basis which is also a Riesz
basis of $QH$.
\end{proposition}
\begin{proof}
Let $\delta_j=2^{-j-8}$, $k_1=2$. Choose $A_1$ by
Proposition~\ref{approxlemma} with $\smo{A_1-Q}{k_1+3}\le\delta_1$.
At step $j$, $k_j$, $A_j$ and $U_{j-1}=T_1\cdots T_{j-1}$ are known,
where $U_0=I$ and $\smo{A_j-Q}{k_j+3}\le\delta_j$.
Choose $r$ so that $\nn{U_{j-1}x}_{a_j}\bnd\nn{x}_{a_r}$.
Take a common $l$ in Lemma~\ref{control}(i) for $A_j$ and $I-A_j$
at level $r$ and set
\[
                  d_j=l+4,\qquad k_{j+1}=\max\{k_j+1,d_j\}.
\]
Only now choose $A_{j+1}$ by Proposition~\ref{approxlemma} with
$\smo{A_{j+1}-Q}{k_{j+1}+3}\le\delta_{j+1}$. The hypotheses of
Lemma~\ref{intertwine}, including the extra bound at $l+3$, hold
for $A_j,A_{j+1}$. Its operator $T_j$ gives $U_j=U_{j-1}T_j$ with
\begin{equation}\label{products}
 U_j A_{j+1}=A_1U_j,\qquad
 \nn{U_jx}_{a_j}\bnd\nn{x}_{a_{d_j}},\qquad
 \smo{T_j-I}{k_j}\le6\delta_j .
\end{equation}

The constant in the middle estimate of \eqref{products} may depend
on $A_{j+1}$. Its input level $d_j$ was fixed before $A_{j+1}$ was chosen.

The products and their inverses converge in operator norm on $H$
to inverse operators $U,U^{-1}$. Indeed the deviations of the factors
and their inverses from $I$ are summable by the Neumann series.
For fixed $j$ and $i>j$ we have $k_i\ge d_j$ and $a_{d_j}\ge1$.
Hence
\[
  \nn{T_i-I}_{H(a_{d_j})\to H(a_{d_j})}
     \le \smo{T_i-I}{k_i}\le 6\delta_i .
\]
Thus the tail $T_{j+1}\cdots T_m$ also converges in operator norm
on $H(a_{d_j})$. By density, the middle estimate in \eqref{products}
gives a bounded map $U_j:H(a_{d_j})\to H(a_j)$ agreeing with the
restriction of $U_j$ from $H$.
Composing with the limiting tail controls $U$ at level $j$.
This proves continuity on $X$.
For the inverse, choose $m$ with $k_m\ge j$. In
$U_i^{-1}=T_i^{-1}\cdots T_m^{-1}U_{m-1}^{-1}$ the left product
converges on $H(a_j)$, while the fixed right factor is continuous
on $X$. Thus $U^{-1}$ acts continuously on $X$. Passing to the
limit in \eqref{products} gives $UQ=A_1U$.

Take the orthonormal basis of $A_1H$ furnished by
Proposition~\ref{approxlemma}. Finite diagonal multipliers in this
basis with coefficients of modulus at most one, extended by zero on
the orthogonal complement, are contractions in a common admissible
band. They are equicontinuous on $X$. The net of finite partial sums
converges to $A_1$ on $c_{00}$, since only finitely many groups meet
any given finite set of coordinates. Density gives convergence on
$X$. Transport by $U^{-1}$ yields the asserted basis, with the
Hilbert space bounds following from invertibility on $H$.
\end{proof}
\section{Replacing differences of projections}\label{ranks}

In the second construction the ranges of the new projections may
overlap. We must exclude a kernel in the synthesis map from their
external Hilbert sum. At each finite stage a lower bound for the
Gram operator suffices. The individual summands may have arbitrary
dimension.

\begin{lemma}\label{ranklemma}
Let $P$ be an orthogonal projection on a Hilbert space $H$.
Let $F_0=0$ and let $F_j,\Pi_j$ be orthogonal projections on $H$
such that $F_j\to P$ strongly. Put
\[
 S_m=\sum_{j\le m}\Pi_j,\qquad d_m=\nn{S_m-F_m},\qquad
 d_0=0,\qquad \eta=\sup_m d_m .
\]
Suppose
\begin{equation}\label{criterion}
                     d_{m-1}+2d_m<1\qquad(m\ge1).
\end{equation}
In particular it suffices that $\eta<1/3$. Then $W(y_j)=\sum_j y_j$
defines a bounded operator from $\YY=\bigoplus_j\Pi_jH$ into $H$,
and $L=PW:\YY\to PH$ is an isomorphism with
\[
  \nn{LL^*-I_{PH}}\le\eta,\qquad
  \sqrt{1-\eta}\,\nn{y}\le\nn{Ly}\le\sqrt{1+\eta}\,\nn{y}.
\]
For finite lists continue $F_m$ by $P$ and $\Pi_m$ by zero.
\end{lemma}
\begin{proof}
We have $\eta\le1/2$. Let $W_m$ be synthesis on
$\YY_m=\bigoplus_{j\le m}\Pi_jH$, and let $G_m=W_m^*W_m$.
Since $W_mW_m^*=S_m$, we have $\nn{G_m}\le1+d_m$, so $W$ extends
by continuity to $\YY$. The map $B_m=F_m W_m:\YY_m\to F_mH$
is onto because $B_m B_m^*=F_mS_mF_m|_{F_mH}\ge(1-d_m)I$.
We show by induction that $B_m$ is bijective. For $m=0$ this
holds on the zero space. If $B_{m-1}$ is bijective, the preceding
bound for $B_{m-1}B_{m-1}^*$ implies
$G_{m-1}\ge B_{m-1}^*B_{m-1}\ge(1-d_{m-1})I$.
On $\YY_{m-1}\oplus\Pi_mH$ the diagonal blocks of $G_m$ are
$G_{m-1}$ and $I$. For $(u,v)$ with both components nonzero,
compress $G_m$ to the plane spanned by $(u,0)$ and $(0,v)$.
The trace is at least $2-d_{m-1}$ and the larger eigenvalue at most
$1+d_m$. The resulting lower bound also holds when one component
vanishes. Thus
\[
           G_m\ge(1-d_{m-1}-d_m)I,\qquad 1-d_{m-1}-d_m>d_m .
\]
For $B_my=0$ put $x=W_my$. Then $F_mx=0$, so
\[
  d_m\nn{x}^2\ge\ip{S_mx}{x}=\nn{G_my}^2
       \ge(1-d_{m-1}-d_m)\ip{G_my}{y}
       =(1-d_{m-1}-d_m)\nn{x}^2 .
\]
Thus $x=0$ and hence $y=0$ by the lower bound for $G_m$. This
completes the induction. In particular, in the finite-rank case
\begin{equation}\label{rankid}
               \dim\YY_m=\sum_{j\le m}\rank\Pi_j=\rank F_m .
\end{equation}

Since $B_m$ is bijective, $\nn{B_my}\ge\sqrt{1-d_m}\nn{y}$.
For finitely supported $y\in\YY$ and every sufficiently large $m$
we have $B_my=F_m Wy$ after identifying $y$ with its truncation.
Letting $m\to\infty$ gives $\nn{PWy}\ge\sqrt{1-\eta}\nn{y}$.
This bound passes to $\YY$ by density. Finally
$S_m=WE_mW^*\to WW^*$ strongly, where $E_m$ retains the first
$m$ summands. Taking strong limits in $P(S_m-F_m)P$ gives
$\nn{LL^*-I_{PH}}\le\eta$, which implies surjectivity.
\end{proof}

\begin{remark}\label{sharp}
The constant $1/3$ is sharp for a criterion in terms of $\eta$ alone.
Let $\one_m$ be the vector of ones in $\R^m$. In
$H=\one_4^\perp\subset\R^4$ take $P=I_H$ and the four unit vectors
\[
 u_j=\sqrt{4/3}\,(e_j-\one_4/4),\qquad \Pi_j=u_ju_j^* .
\]
The Gram matrix of the first $m$ vectors is
$(4I_m-\one_m\one_m^*)/3$. Its eigenvalues are $4/3$ with
multiplicity $m-1$ and $(4-m)/3$. For
$F_m=\one_{[1/2,\infty)}(S_m)$ we get $F_4=P$, $d_1=0$ and
$d_2=d_3=d_4=1/3$. Yet $\sum_{j=1}^4 u_j=0$, so $L$ has a kernel.
\end{remark}

\section{Finite intervals in class \texorpdfstring{$(d_2)$}{(d2)}}\label{split}

Here $X=\bigcap_r H(1/w_r)$ with the normalized weights of
\eqref{d2scale}. We use intervals $J=[a,b]\cap\N$, allowing
$b=\infty$, and write $H_J=D_JH$, $X_J=D_JX$.
In this section $P$ denotes an orthogonal projection on $H_J$
extending continuously to $X_J$. The estimates are uniform for any
family of such projections satisfying
\[
 \forall c\ \exists p\ge c,\ C\quad
 \nn{Px}_{1/w_c}\le C\nn{x}_{1/w_p}\quad\text{for all members}.
\]
The same letter $J$ may index distinct copies of an interval.
Fix the starting level $p$ and take a cofinal subsequence
$v_1=w_p,v_2,\ldots$ such that uniformly
\begin{equation}\label{vscale}
 \nn{Px}_{v_{r+1}}\bnd\nn{x}_{v_r},\qquad
 v_{r+1}^2\bnd v_r,\qquad 1\le v_{r+1}\le v_r,\qquad
                        \sum_i v_r(i)^{-1}<\infty .
\end{equation}
This follows by duality as in \eqref{d2scale}.

\begin{proposition}\label{splitprop}
Given $0<\epsilon<1/3$, each member admits finite intervals
$I_j\subset J$ of multiplicity at most three and orthogonal projections
$\Pi_j$ supported on $I_j$, with uniform estimates
\begin{align}
  v_7(\max I_j)&\bnd v_1(\min I_j),\label{width}\\
  \forall r\ \exists h,C\quad
             \nn{\Pi_j x}_{1/v_r}&\le C\nn{x}_{1/v_h}\quad\text{for all }j .
             \label{blockequic}
\end{align}
The operator $L(y)=P\sum_j y_j$ is a Hilbert space isomorphism
from $\YY=\bigoplus_j\Pi_j H_J$ onto $PH_J$, with
\begin{equation}\label{splitbounds}
   \sqrt{1-\epsilon}\,\nn{y}\le\nn{Ly}\le\sqrt{1+\epsilon}\,\nn{y}.
\end{equation}
It extends to an isomorphism from
\[
 Y=\left\{(y_j): y_j\in\Pi_jH_J,\quad
      q_r(y)^2=\sum_j\nn{y_j}_{1/v_r}^2<\infty\ \text{for every }r\right\}
\]
onto $P(X_J)$. For every $r$ some $h,C$ work throughout the family in
\[
  \nn{Ly}_{1/v_r}\le C q_h(y),\qquad
  q_r(L^{-1}x)\le C\nn{x}_{1/v_h}.
\]
In particular, if $\nn{Pz}_{1/w_c}\le C\nn{z}_{1/w_p}$ was fixed
before the partition, then
\begin{equation}\label{prior}
             \nn{Ly}_{1/w_c}\le C\sqrt3\,q_1(y).
\end{equation}
\end{proposition}

\begin{proof}
\step{Bounds for individual cuts}
Use \eqref{cuts} for $P$ at $\theta=1/2$ in $H_J$.
For $Py=y$ and $y\in H_J(v_r)$, where the subscript restricts
the support, \eqref{single} gives
\[
 \amp{L_n}{v_{r+1}}\bnd v_r(n),\qquad
 \nn{R_n y}\bnd\nn{y}_{v_r}/v_r(n).
\]
By \eqref{inter},
\[
 \nn{R_n y}_{v_{r+2}}^2\bnd
 \frac{\nn{y}_{v_r}}{v_r(n)}
      \big(\nn{y}_{v_r}+v_r(n)\nn{y}\big)\bnd\nn{y}_{v_r}^2.
\]
Apply this with $y=Px$ and index $r+1$. We weaken the resulting
bound at $r+3$ by one level to obtain, uniformly in $J,n$,
\begin{equation}\label{cutbound}
       \nn{L_n x}_{v_{r+4}}+\nn{R_n x}_{v_{r+4}}\bnd\nn{x}_{v_r}.
\end{equation}

\step{The length of the intervals}
On all of $\N$ define
\[
 f(n)=\max\{m\ge n:v_{2d+1}(m)\le v_{2d-1}(n),\quad d=1,2,3\}.
\]
The set contains $n$ and is finite since the weights tend to infinity.
The function is nondecreasing and $v_7(f^3(n))\le v_1(n)$.
Fix $s=9$. Whenever $m\ge f(n)$, one of the three tests fails
at $m+1$. Using the corresponding $d$ gives
\begin{equation}\label{smallcorner}
 \nn{D_{>m} P D_n}
 \bnd \frac{v_{2d-1}(n)}{v_{2d}(m+1)}
 \le \frac{v_{2d+1}(m+1)}{v_{2d}(m+1)}
 \bnd v_s(m)^{-4}.
\end{equation}
Indeed, the second ratio is at most a constant times
$1/v_{2d+1}(m+1)$ and at least two successive squarings remain
between that level and $s$.

Choose $N$ large, common to the family, and set
\[
 n_1=\min(b,\max(a,N)),\qquad
 n_{j+1}=\min(b,\max(f(n_j),n_j+1)).
\]
Stop on reaching a finite right endpoint. Put $F_0=0$,
$F_j=L_{n_j}$ and $V_j=F_j-F_{j-1}$. Then $F_j\le P$,
$F_j\to P$ strongly, and $F_j=P$ on reaching $b$. Define
\begin{align*}
 u_j&=\min(b,f(n_j)),\qquad l_1=a,\\
 l_j&=\max(a,\min\{i:f(i)>n_{j-1}\})\quad(j>1),\\
 I_j&=[l_j,u_j]\cap\N,\qquad D^{[j]}=D_{I_j}.
\end{align*}
For $j>1$, $l_j\le n_j$ and $f(l_j)\ge n_{j-1}+1$.
As in \eqref{threeiter}, $n_j\le f^2(l_j)$ and $u_j\le f^3(l_j)$. For $j=1$ the same conclusion holds if $a\ge N$,
and otherwise $u_1\le f(N)$. This proves \eqref{width}. If $j+3$
exists, then $u_j\le n_{j+1}$ and $f(n_{j+1})\le n_{j+2}$.
Thus $u_j<l_{j+3}$, proving the multiplicity bound.
\step{Localization and the defect of idempotence}
All coordinate cuts below are restricted to $J$.
Put $b'=n_j$ and, for $j>1$, $a'=n_{j-1}$. Then
\begin{align}
  \nn{D_{>u_j}V_j}&\bnd v_s(b')^{-4}, \label{top}\\
  \nn{D_{<l_j}V_j}&\bnd v_s(a')^{-4}\quad(j>1),\label{bottom}\\
  \nn{L_{a'}R_{b'}}&\bnd v_s(a')^{-4}\quad(j>1).\label{defect}
\end{align}
For \eqref{top} the error is zero if $u_j=b$. Otherwise use
\eqref{fact} for both low cuts and \eqref{smallcorner} at $b',u_j$.
For \eqref{bottom} write $V_j=R_{a'}-R_{b'}$ and use the adjoint
corner estimate with $f(l_j-1)\le a'$ if $l_j>a$. For
\eqref{defect} use \eqref{cross} with $b'\ge f(a')$, unless
$b'=b$, in which case $R_{b'}=0$.

Write $\wmo{T}{r}=\amp{T}{v_r}$, $\nu_1=n_1$, $\nu_j=n_{j-1}$
for $j>1$, and $G_j=D^{[j]}V_jD^{[j]}$. We claim that
\begin{equation}\label{weighteddef}
 \wmo{G_j-V_j}{s+6}+\wmo{V_j^2-V_j}{s+6}\bnd v_s(\nu_j)^{-1}.
\end{equation}
We will use
\begin{equation}\label{interp2}
                   \wmo{T}{r+1}^2\bnd\nn{T}\wmo{T}{r}
\end{equation}
from \eqref{inter} and \eqref{vscale}. At the upper end,
$D_{>u_j}V_j$ and $V_jD_{>u_j}$ have norms $\wmo{\cdot}{s+1}$
at most $C v_s(b')$ by the bound on $L_n$. Their Hilbert norms
satisfy \eqref{top} by self-adjointness of $V_j$. Equation
\eqref{interp2} therefore gives an upper bound $C v_s(b')^{-3/2}$
at level $s+2$.

At the lower end, $\wmo{D_{<l_j}V_j}{s+4}\le 2v_s(a')$ by support,
since $l_j-1\le a'$. For $V_jD_{<l_j}$ the same bound up to a
constant follows from \eqref{cutbound} applied to the low cuts.
Here one needs the weighted estimate in addition to self-adjointness.
Use \eqref{bottom} and \eqref{interp2}, then combine the ends by
$V-DVD=(I-D)V+DV(I-D)$. There is no lower error at $j=1$.

For $j>1$ the exact identity
\[
           V_j^2-V_j=L_{a'}R_{b'}+R_{b'}L_{a'}
\]
uses only $L_n\le P$. The first product has norm
$\wmo{\cdot}{s+1}$ at most $C v_s(a')$, and the second has this
bound at level $s+5$ by \eqref{cutbound}. Equations \eqref{defect}
and \eqref{interp2} give the power $-3/2$ again. As $v_s\ge1$
and $V_1$ itself is a projection, this proves \eqref{weighteddef}.

\step{Correction on finite intervals}
Each $G_j$ is a self-adjoint contraction, since $-I\le V_j\le I$.
In the identity
\[
 G_j^2-V_j^2=G_j(G_j-V_j)+(G_j-V_j)V_j
\]
apply \eqref{cutbound} to $G_j$ as a map from $H_J(v_{s+6})$ to
$H_J(v_{s+10})$. Indeed, both coordinate compressions are contractions
at every level. The factor $G_j-V_j$ maps $H_J$ to $H_J(v_{s+6})$
by \eqref{weighteddef}. In the second term we use $\nn{V_j}\le1$ on
$H_J$ and $v_{s+10}\le v_{s+6}$.
Thus \eqref{weighteddef} and \eqref{round} give
\begin{equation}\label{smallpert}
 \Pi_j=\cut(G_j),\qquad \wmo{\Pi_j-V_j}{s+10}\bnd v_s(\nu_j)^{-1}.
\end{equation}
The projections $\Pi_j$ are supported on $I_j$. If $n_1=b$ every
error is zero. Otherwise $\nu_j\ge N$ and a value occurs at most twice.
The constants in \eqref{smallpert} are independent of $N,J,j$. Hence
\begin{equation}\label{sumerr}
 \sup_J\sum_j\nn{\Pi_j-V_j}
 \le\sup_J\sum_j\wmo{\Pi_j-V_j}{s+10}
 \le 2C\sum_{d\ge N} v_s(d)^{-1}=:\tau_N\longrightarrow0.
\end{equation}
Here the suprema are taken over members of the family, and the
last limit follows from \eqref{vscale}. Choose $N$ with
$\tau_N\le\epsilon$. Since $\sum_{j\le m} V_j=F_m$, the errors
in Lemma~\ref{ranklemma} satisfy $d_m\le\tau_N\le\epsilon<1/3$.
The lemma gives \eqref{splitbounds} and the Hilbert space assertion.

\step{The Fr\'echet topologies}
From \eqref{cutbound} and \eqref{smallpert}, for
$h=\max\{r+4,s+10\}$ we have
$\nn{\Pi_jx}_{v_h}\bnd\nn{x}_{v_r}$. By duality this proves
\eqref{blockequic}. Since $\Pi_j=\Pi_jD^{[j]}$ and the multiplicity
is at most three,
\[
       \sum_j\nn{\Pi_jx}_{1/v_r}^2\bnd
       \sum_j\nn{D^{[j]}x}_{1/v_h}^2\le3\nn{x}_{1/v_h}^2 .
\]
Thus $W^*x=(\Pi_jx)_j$ extends continuously into $Y$.
Pointwise Cauchy--Schwarz at each coordinate gives
$\nn{\sum_j y_j}_{1/v_r}\le\sqrt3\,q_r(y)$, first for finite sums
and then by completion. This proves continuity of $L$ and
\eqref{prior} with exactly the preassigned input level.

On $PH_J$, write $LL^*=I+K_0$, where
$K_0=P(WW^*-P)P$ is defined on $H_J$. The sum
$\sum_j(\Pi_j-V_j)$ converges in operator norm from $H_J$ to
$H_J(v_{s+10})$ by \eqref{sumerr}, and its sum on $H_J$ is $WW^*-P$.
Consequently
\[
   \nn{K_0x}_{v_{s+11}}\bnd\tau_N\nn{x},\qquad
   \nn{K_0x}\bnd\tau_N\nn{x}_{1/v_{s+11}},
\]
by \eqref{vscale} and self-adjointness. Since
$\nn{(LL^*)^{-1}}\le(1-\epsilon)^{-1}$ on $PH_J$, the identity
\[
           (LL^*)^{-1}x=x-(LL^*)^{-1}K_0x
\]
gives a continuous extension to $P(X_J)$, uniformly in $J$.
Indeed the second term is bounded in $H_J$ by a constant times
$\nn{x}_{1/v_{s+11}}$, and each reciprocal norm is bounded by the
Hilbert norm. On $PH_J$ we have
$L^{-1}=L^*(LL^*)^{-1}=W^*(LL^*)^{-1}$, since $L^*=W^*P$ there.
Combining these estimates with the bound for $W^*$ gives
\[
 q_r(L^{-1}x)=q_r\big(W^*(LL^*)^{-1}x\big)
       \bnd \nn{x}_{1/v_h},\qquad h=\max\{r+4,s+11\}.
\]
Thus $L^{-1}$ extends continuously.
The inverse identities extend by density of $PH_J$ in $P(X_J)$
and of the finite sums in $Y$. This proves all assertions.
\end{proof}

\section{Iteration in class \texorpdfstring{$(d_2)$}{(d2)}}\label{iteration}

\begin{proposition}\label{exist2}
In class $\dII$, $QX$ has an unconditional basis which is also a Riesz
basis of $QH$.
\end{proposition}
\begin{proof}
Fix any summable sequence $(\epsilon_k)_{k\ge1}$ with
$0<\epsilon_k<1/3$. At stage zero take the single interval $\N$ and the projection $Q$.
At stage $k$ use separate copies of the resulting intervals $J$
with their projections $P_J$. Write $Z_k$ for the space of families
$y_J\in P_J(X_J)$ with
\[
          p_r(y)=\left(\sum_J\nn{y_J}_{1/w_r}^2\right)^{1/2}
                      <\infty\qquad(r\ge1)
\]
and $\HH_k$ for the Hilbert sum of the $P_JH_J$. Thus $Z_0=QX$,
$\HH_0=QH$. All intervals after the first step are finite.
The uniform bounds of Proposition~\ref{splitprop} allow us to sum
squares over the parent intervals and repeat the construction.
Every selected sequence of weights is cofinal, so it defines the
same topology at that stage.

\step{Choice of levels}
Suppose $M_{k-1}:Z_{k-1}\to QX$ is the product of the preceding
synthesis isomorphisms, with $M_0=I$. Choose $c$ with
$p_k(M_{k-1}z)\bnd p_c(z)$. Next choose $p\ge c$ such that
$\nn{P_Jx}_{1/w_c}\bnd\nn{x}_{1/w_p}$ for all current projections.
This choice is possible by \eqref{blockequic}. Apply
Proposition~\ref{splitprop} with this $p$ and
$\epsilon_k$. Write $L_k$ for the direct sum of the
synthesis maps, and $M_k=M_{k-1}L_k$. By \eqref{prior} and
\eqref{width} there is an $h$ with $w_h=v_7$ and
\begin{equation}\label{iterbound}
       p_k(M_k y)\bnd p_p(y),\qquad
       w_h(\max I)\bnd w_p(\min I)
\end{equation}
for each new interval $I$. Constants may depend on $k$.
Previously finished summands are carried along by the identity.
At each stage they are finite in number and finite-dimensional, so
the bounds extend to them by increasing the constants.

\step{Finishing each first-stage summand}
Enumerate the intervals of the first stage. At step $k\ge2$,
after subdivision, finish all descendants of the $(k-1)$-st such
interval if it exists. Each finite parent has only finitely many
children. Choose arbitrary orthonormal bases in the finished ranges
and transport them by $M_k$. Every finite product of consecutive
synthesis maps and its inverse have Hilbert norms at most
\[
                     C=\prod_{k\ge1}(1-\epsilon_k)^{-1/2}<\infty
\]
by \eqref{splitbounds}. Any finite collection of the transported
vectors can be considered at a common stage at which all its
summands have been finished. This proves the Riesz inequalities.
Every first-stage summand is exhausted by its finished descendants,
since each subdivision is onto in that summand. Finite sums of
first-stage summands are dense in $\HH_1$ and in $Z_1$ by the
respective square sums. Thus the vectors are complete in both spaces
after transport to stage zero.

\step{Control of all finite multipliers}
For a finite set of basis vectors and coefficients of modulus at most
one, take a stage by which they have all been chosen. Apply their
diagonal multiplier there, zero on all other vectors and unfinished
summands, and conjugate by the synthesis to stage zero. The operator
$D'$ thus defined is continuous on $QX$ and independent of later
stages because finished summands remain unchanged. Single-coordinate
multipliers in particular give continuous coefficient functionals.

Fix an output level $k$ and use the indices $p,h$ of
\eqref{iterbound}. Realize the multiplier at a common stage $n\ge k$
and denote it there by $D$. Then
\[
 M_k^{-1}D'M_k=TDT^{-1},\qquad T=L_{k+1}\cdots L_n,
\]
with $T=I$ if $n=k$. Each stage-$k$ summand is invariant under
$TDT^{-1}$, since the later maps act within its descendants.
The restriction $D'_I$ to each such summand has Hilbert norm at most $C^2$.
For $y$ in this summand,
\[
 \nn{D'_I y}_{1/w_p}\le\frac{C^2\nn{y}}{w_p(\min I)}
        \bnd\frac{\nn{y}}{w_h(\max I)}\le\nn{y}_{1/w_h}.
\]
Summing squares and using \eqref{iterbound} gives
\[
        p_k(D'x)\bnd p_h(M_k^{-1}x)\bnd p_t(x)
\]
for some $t$ independent of the multiplier. This final input level
is chosen after the partition, whereas $p$ was fixed before it.
The finite partial sums converge to the identity on the dense
span and hence on $QX$ by equicontinuity. The estimates for all
finite multipliers give unconditionality.
\end{proof}
\section{Absolute bases and coordinate projections}\label{conclude}

\begin{proof}[Proof of Theorem~\ref{main}]
Let $\gamma_r=a_r$ in class $\dI$ and $\gamma_r=1/w_r$ in class
$\dII$. We have $\sum_i\gamma_r(i)/\gamma_{r+1}(i)<\infty$ in both
models. For the basis $(u_j)_{j\in\Lambda}$ of $QX$ constructed in
Proposition~\ref{exist1} or \ref{exist2}, let $c_j(x)$ be the
coefficient of $u_j$ in $Qx$. On $H\cap X$ these are the
coefficients given by the biorthogonal dual of the Riesz basis of
$QH$, by compatibility of the synthesis maps. In class $\dII$
we use their individual continuous extensions to $X$, even when
$x\notin H$. These conventions include finite and empty $\Lambda$.

The finite multipliers of modulus at most one are equicontinuous.
For each fixed $i$ and any finite set of $j$ choose the phases
so that all contributions to coordinate $i$ have the same sign.
At level $r+1$ the multiplier estimate gives, for some $h$,
\[
       \sum_j |c_j(x)|\,|u_j(i)|
                 \le C\nn{x}_{\gamma_h}/\gamma_{r+1}(i).
\]
Thus
\begin{equation}\label{abs}
 \sum_j |c_j(x)|\nn{u_j}_{\gamma_r}
 \le\sum_i\gamma_r(i)\sum_j |c_j(x)|\,|u_j(i)|
 \le C\nn{x}_{\gamma_h}\sum_i\frac{\gamma_r(i)}{\gamma_{r+1}(i)} .
\end{equation}
This proves absoluteness. Transport through Lemma~\ref{ortho} and
the initial diagonal isomorphism proves (i).

Apply (i) also to $I-P$. Interleave one fixed basis of $P(E)$
with a basis of $(I-P)(E)$, keeping the order in each. The result
is a basis of $E$ by the topological direct sum decomposition.
By the theorem of Crone and Robinson \cite{CR}, see also \cite{Dj},
any two bases of a nuclear Fr\'echet space with a regular basis are
quasi-equivalent. Apply it in $E$ to the interleaved basis and the
unit vectors. A diagonal multiplier of modulus one makes all the
scalars positive. Over $\R$ one may first complexify the two bases
and then remove the phases. The resulting isomorphism and its inverse
preserve the closed real spans. Denote the automorphism by $V_0$
and let $J$ be the set of indices assigned to the first family.
Then $V_0P=D_JV_0$ on the interleaved basis and hence on $E$.

Now fix this $J$ and let $(x_j)$ be any basis of $P(E)$.
The space $E_J$ inherits regularity and nuclearity by restriction
of \eqref{reg} to $J$ in increasing order. Applying the same theorem
in $E_J$ gives an automorphism $B$ of $E_J$ carrying $(V_0x_j)$
to $(\lambda_j e_{i_j})$ as in (ii). For finite $J$ use elementary
linear algebra, including the zero space. Extend $B$ by the identity
on $E_{\N\setminus J}$. The extension commutes with $D_J$, so
$V=BV_0$ works for the prescribed basis.
\end{proof}

\begin{remark}\label{part}
The abstract of \cite{D} and the discussion preceding its Theorem~2.2
refer to a part of the unit-vector basis. The printed theorem on
p.~19 omits this qualification. The distinction matters even in
infinite dimension. Take $a_r(i)=\exp((1-1/r)i)$ and $J=\{2^n:n\ge1\}$.
The ratios in \eqref{reg} are decreasing and summable, and
$a_r a_t\le a_{2r}^2$. If $U:E\to E_J$ were an isomorphic embedding,
there would be $r,h,C,C'$ such that
\[
           \nn{x}_{a_1}\le C\nn{Ux}_{a_r},\qquad
           \nn{Ux}_{a_{r+1}}\le C'\nn{x}_{a_h}.
\]
In the span of $e_1,\ldots,e_n$ take a nonzero $x$ for which the
first $n-1$ coordinates of $Ux$ in $J$ vanish. With
$\delta=1/(r(r+1))$ we obtain
\[
 \nn{x}_{a_1}\le C\e^{-\delta 2^n}\nn{Ux}_{a_{r+1}}
       \le CC'\e^{n-\delta 2^n}\nn{x}_{a_1},
\]
a contradiction. Hence $E_J$ cannot have a basis quasi-equivalent
to the entire canonical basis of $E$.
\end{remark}

\section{Two projections and mixed products}\label{two}

A continuous linear operator is called compact if it maps some
neighbourhood of zero into a relatively compact set. We write $1$
for the identity in operator formulas.

\subsection{Splitting a projection}
The next lemma treats the image and the kernel by a single change of
variables. Only the case $m=1$ is needed for Theorem~\ref{mixed}.

\begin{lemma}\label{twoproj}
Let $P,Q$ be projections on a Fr\'echet space $X$, and put
\[
           L=(P-Q)^2,\qquad K=L(1-L).
\]
If $K^m$ is compact for some positive integer $m$, there is a projection
$S$ commuting with $P$ and $Q$ such that
\[
 M=QS+(1-Q)(1-S),\qquad V=PM+(1-P)(1-M)
\]
satisfy $V\in\Aut(X)$ and $V^{-1}PV=M$. In particular, $M$ commutes
with $Q$. On $\ker K$ we have $S=1-L$.
\end{lemma}

\begin{proof}
Suppose first that the scalars are complex. The identity
$L=P+Q-PQ-QP$ shows that $L$ commutes with both projections.
We separate $0$ from $1$ in the spectrum of $L$ by reducing the
resolvent calculation to a compact operator on a Banach space.

Choose a continuous seminorm $p$ such that $K^m\{x:p(x)\le1\}$ is
relatively compact. Let $J:X\to H$ be the canonical map to the
Banach completion of $X/\ker p$ in the induced norm. For every
continuous seminorm $q$ we have $q(K^mx)\le C_qp(x)$.
Completeness of $X$ gives $K^m=TJ$ with $T:H\to X$ continuous.
The image under $T$ of the open unit ball lies in the closure of
$K^m\{x:p(x)\le1\}$. In particular $JT$ is compact on $H$.

Put $w=z(1-z)$. When $w^m\notin\{0\}\cup\sigma(JT)$ we have
\begin{align*}
 (w^m-K^m)^{-1}
   &=w^{-m}\big[1+T(w^m-JT)^{-1}J\big],\\
 (w-K)^{-1}
   &=\Big(\sum_{j=0}^{m-1}w^{m-1-j}K^j\Big)(w^m-K^m)^{-1},\\
 R(z)=(z-L)^{-1}&=((1-z)-L)(w-K)^{-1}.
\end{align*}
The first identity follows by multiplication on either side. The
last one uses $(z-L)((1-z)-L)=w-K$. The excluded values of $z$
form a closed countable set by the Riesz--Schauder theorem.
Choose a positively oriented circle $\Gamma$ about zero with radius
in $(0,1)$ disjoint from this set. Define
\[
 S=\frac{1}{2\pi i}\int_\Gamma R(z)\,dz,\quad
 H_0=\frac{1}{2\pi i}\int_\Gamma\frac{R(z)}{1-z}\,dz,\quad
 H_1=-\frac{1}{2\pi i}\int_\Gamma\frac{R(z)}{z}\,dz .
\]
The integrals are taken on each vector. The formulas give holomorphy
on an annulus about $\Gamma$ and equicontinuity on its compact
subsets. Thus the integrals define continuous operators. They commute
with one another and with $P,Q,L$.

To check $S^2=S$, integrate
\[
 R(z)R(\zeta)=\frac{R(\zeta)-R(z)}{z-\zeta}
\]
over two nearby circles in the annulus, with $z$ on the outer one.
The first term gives $S$ and the second zero. Since $LR(z)=zR(z)-1$,
we obtain $(1-L)H_0=S$ and $LH_1=1-S$. If $Kx=0$, then
$x=(1-L)x+Lx$ with the two terms in $\ker L$ and $\ker(1-L)$,
respectively. Integrating the scalar resolvents $1/z$ and $1/(z-1)$
there gives $Sx=(1-L)x$.

Now $M$ is a projection commuting with $Q$. Set $U=P+M-1$.
Then $PU=UM=PM$. On $SX$ we have $M=Q$, and on $(1-S)X$ we
have $M=1-Q$. As $(P+Q-1)^2=1-L$, we get
\[
 U^2=(1-L)S+L(1-S),\qquad
 (U^2)^{-1}=H_0S+H_1(1-S).
\]
Consequently $U$ is invertible. The operator
$V=U(2M-1)$ has the asserted formula and satisfies $PV=VM$.
For real $X$ use complexification. Compactness of $K^m$ is preserved,
and the symmetry of the circle and the resolvent under conjugation
makes $S$ commute with conjugation. Restricting $V$ and its inverse
to the real space completes the proof.
\end{proof}

\begin{corollary}\label{splitblock}
Let $P=\left(\begin{smallmatrix}A&B\\ C&D\end{smallmatrix}\right)$
be a projection on $Y\times Z$, where $Y,Z$ are Fr\'echet spaces.
If some positive power of $BC$ is compact, there is an automorphism
$V$ with $V^{-1}PV=A'\oplus D'$ for projections $A',D'$ on
$Y,Z$, respectively. Identifying $Z$ with $\{0\}\times Z$, we may
choose $V$ such that
\begin{equation}\label{fix}
 V|_{Z\cap P^{-1}(Z)}=1,\qquad V(Z)\subseteq Z+P(Z).
\end{equation}
The subspace $Z\cap P^{-1}(Z)$ is invariant under both $P$ and
$V^{-1}PV$.
\end{corollary}
\begin{proof}
Take $Q(y,z)=(y,0)$. Direct multiplication gives
\[
 L=\diag(1-A,D),\qquad K=\diag(BC,CB).
\]
If $(BC)^k$ is compact then so is $(CB)^{k+1}=C(BC)^kB$.
Apply Lemma~\ref{twoproj}. The projection $M$ commutes with $Q$, so it
has the asserted block form. For $x=(0,z)\in Z\cap P^{-1}(Z)$
we have $Bz=0$, hence $Kx=0$ and $Sx=(1-L)x$. Thus
$Mx=(0,Dz)=Px$ and the formula for $V$ gives $Vx=x$.
The subspace is $P$-invariant by $P^2=P$, and $M$ agrees with
$P$ there. Finally $M$ preserves $Z$, so $V=PM+(1-P)(1-M)$
maps $Z$ into $Z+P(Z)$.
\end{proof}

\subsection{Application to opposite classes}
\begin{proof}[Proof of Theorem~\ref{mixed}]
We verify the compactness assertion of Zaharyuta
\cite[Theorem~2]{Z} directly. Write
$p_r(x)=\sum_i a_r(i)|x_i|$ and $q_s(y)=\sum_j b_s(j)|y_j|$.
For a continuous $B:F\to E$ choose $r_0$ as in \eqref{def1},
then $s_0$ with $p_{r_0}(By)\bnd q_{s_0}(y)$, and finally $s$
as in \eqref{def2} for $s_0$. For any $r$, take $t$ with
$a_r^2\bnd a_{r_0}a_t$ and choose $u$ with
$p_t(By)\bnd q_u(y)$. By Cauchy--Schwarz,
\[
 p_r(Be_j)^2\bnd p_{r_0}(Be_j)p_t(Be_j)
   \bnd b_{s_0}(j)b_u(j)\bnd b_s(j)^2 .
\]
Summing columns gives $p_r(By)\le C_r q_s(y)$, first on $c_{00}$
and then on $F$. The same $s$ works for all $r$. The image of the
$q_s$-unit ball is bounded, hence relatively compact in the nuclear
Fr\'echet space $E$.

Write $P=\left(\begin{smallmatrix}A&B\\ C&D\end{smallmatrix}\right)$.
Since $B$ is compact, so are $BC$ and $CB$.
By Corollary~\ref{splitblock} there is an automorphism $V_0$ with
$V_0^{-1}PV_0=P_E\oplus P_F$. Take $V_E,V_F$ from
Theorem~\ref{main}(ii) for $P_E,P_F$, respectively.
Then $V=(V_E\oplus V_F)V_0^{-1}$ gives the asserted conjugacy. Interleaving the coordinate bases
gives absolute bases of the range and the kernel, with the usual
conventions for finite and empty sets.
\end{proof}

\begin{corollary}\label{family}
Let $X$ be as in Theorem~\ref{main} or Theorem~\ref{mixed}.
For any finite family of pairwise commuting projections on $X$ there
is a single automorphism conjugating all of them to coordinate
projections. Thus $X$ has an absolute basis of common eigenvectors.
\end{corollary}
\begin{proof}
The conclusion for a single projection holds also on every coordinate
subspace of $X$. Indeed, an infinite coordinate subsequence inherits
regularity, nuclearity and the class inequalities. In the product
case Corollary~\ref{splitblock} still applies if either factor is
finite dimensional, and projections on that factor are handled by
linear algebra.

Conjugate the first projection to a coordinate projection. All the
remaining conjugated projections preserve both its image and its
kernel. Use induction on the two coordinate subspaces and combine
the automorphisms by direct sum. This preserves the first projection.
Pulling back the unit vectors gives the required basis.
\end{proof}

\section{Dragilev spaces and power series spaces}\label{dragilev}

\subsection{The classes of the weights}
Let $f:\R\to\R$ be odd and nondecreasing, positive and nonconstant
on $(0,\infty)$. We assume that $g(u)=\log f(\e^u)$ is convex on
$\R$. We follow Dragilev~\cite[\S4, Definition~4 and the discussion
of~(17)]{Drag}. For strictly increasing $f$ and $r=\infty$ see also
Apiola~\cite[p.~66]{A}. Let $0<a_1\le a_2\le\cdots$,
$a_n\to\infty$ and $-\infty<r\le\infty$. Write
\[
 L_f(a,r)=\left\{x\in\K^{\N}:
     \sum_n |x_n|w_t(n)<\infty\quad(t<r)\right\},
 \qquad w_t(n)=\exp f(ta_n).
\]
The indicated norms give the same topology as those for any
increasing sequence of levels tending to $r$. For $r>0$ we may
include level zero and use positive levels thereafter.

We recall Dragilev's classification
\cite[pp.~169--170, before Theorem~12]{Drag} in our notation.
The right derivative of $g$ is nondecreasing, and
$\rho=\lim_{u\to\infty}g'_+(u)$ belongs to $(0,\infty]$ since
some secant has positive slope. The canonical basis is regular.
The weights satisfy the following conditions, independently of
nuclearity.
\[
\begin{array}{c|cc}
     &0<\rho<\infty&\rho=\infty\\ \hline
 r\le0       & \dII&\dII\\
 0<r<\infty  & \dII&\dI\\
 r=\infty    & \dI &\dI
\end{array}
\]

Here are the estimates. The function $\phi(u)=\exp g(u)=f(\e^u)$
is convex. For $0<t<s$ the difference $f(sa_n)-f(ta_n)$ is an
increment of $\phi$ on an interval of fixed length moving to the
right. Thus it is nondecreasing in $n$. For $t<s<0$ use oddness,
and for $t\le0\le s$ use monotonicity. This proves regularity.
For $\lambda>1$, the secant slopes of $g$ on intervals of length
$\log\lambda$ give
\[
       \lim_{x\to\infty}\frac{f(\lambda x)}{f(x)}
     =\begin{cases}\lambda^\rho,&\rho<\infty,\\
                      \infty,&\rho=\infty.\end{cases}
\]
In each entry marked $\dI$, use the base level $0$. For any $0<t<r$
choose $t<s<r$, with $s/t>2^{1/\rho}$ when $\rho<\infty$.
Then $2f(ta_n)\le f(sa_n)$ for all sufficiently large $n$.

For finite $r$ and finite $\rho$ put
$h(v)=\operatorname{sgn}(v)|v|^\rho$. We have
$f(va_n)/f(a_n)\to h(v)$ for each real $v$. Given $t<r$, choose
$t<s<r$ with $2h(s)>h(t)+h(r)$. Then
\[
                 f(ta_n)+f(ra_n)\le 2f(sa_n)
\]
eventually. The same inequality holds for $\rho=\infty$ and
$t<s<r\le0$, since then $f(|t|a_n)\ge2f(|s|a_n)$ eventually.
Replacing $r$ on the left by any $u<r$ proves \eqref{def2}.
In all cases finitely many exceptional coordinates are absorbed
in the constants. The alternatives in the table are exclusive.
Indeed, if both conditions held, the base level $p$ in
\eqref{def1} and the corresponding $s$ in \eqref{def2} would give
$w_v^2\bnd w_p w_t\bnd w_s^2$ for every $v<r$ and a suitable $t<r$.
But $w_v(n)/w_s(n)\to\infty$ for $s<v<r$, by the ratio limit,
oddness and $f(a_n)\to\infty$.

\begin{corollary}\label{dragapp}
Every complemented subspace of a nuclear $L_f(a,r)$ has an absolute
basis. More precisely, for each projection $P$ on this space there
is a set $J\subseteq\N$ such that $P$ is conjugate to $D_J$. If
$J=\{j_1<j_2<\cdots\}$ is infinite, then
\[
                    P(L_f(a,r))\simeq L_f((a_{j_k})_k,r).
\]
For a product of two nuclear Dragilev spaces in opposite classes
of the table, every projection is conjugate to a product of two
coordinate projections. In both assertions the conjugacy can be
chosen simultaneously for any finite commuting family.
\end{corollary}
\begin{proof}
Apply Theorems~\ref{main} and~\ref{mixed} and
Corollary~\ref{family}. Restricting the weights to the retained
coordinates gives the displayed isomorphism.
\end{proof}

For rapidly growing $f$ ($\rho=\infty$), Kondakov \cite[p.~112]{K03}
credits Ahonen~\cite{Ah} with the result that every complemented
subspace of a nuclear $L_f(a,0)$ has an unconditional basis and is
isomorphic to a coordinate subspace. Kondakov
\cite[pp.~112, 114 and~118]{K03} treated $L_f(a,1)$ and noted that
every projection is similar to a diagonal projection. For both cases
see also Kondakov and Efimov \cite[Corollaries~1 and~2, pp.~56--58]{KE03}.

For instance, take $f(t)=\sinh t$ and $a_n=n$. Then
$g'(u)=x\coth x$ with $x=\e^u$, increasing to infinity since
$\sinh x\cosh x>x$ for $x>0$. Also $f'\ge1$, so for $t<s$
we have $w_t(n)/w_s(n)\le\e^{-(s-t)n}$. Thus $L_f(a,1)$ and
$L_f(a,0)$ are nuclear and belong to $\dI$ and $\dII$, respectively.
Corollary~\ref{dragapp} applies to their product. Neither factor is
isomorphic to a power series space by \cite[p.~171, Corollary~2]{Drag}.

\subsection{Finite products}\label{finite}
For an exponent sequence $a$ as above write
\[
 A_1(a)=\lambda^1\big((\e^{-a_n/k})_{k,n\ge1}\big),\qquad
 A_\infty(a)=\lambda^1\big((\e^{k a_n})_{k,n\ge1}\big).
\]
These are the finite and infinite type power series spaces, respectively.
They arise from $f(t)=t$ at $r=0$ and $r=\infty$.
In particular $s=A_\infty((\log(n+1))_n)$.

\begin{theorem}\label{finiteproduct}
Fix a function $f$ as above. Let $X$ be a finite product of nuclear
spaces chosen from
\[
                  L_f(a,r),\qquad A_1(a),\qquad A_\infty(a).
\]
The sequences $a$ and the parameters $r$ may vary independently.
Every finite family of commuting projections on $X$ is simultaneously
conjugate to coordinate projections. In particular every complemented
subspace of $X$ has an absolute basis.
\end{theorem}

\begin{proof}
If $\rho<\infty$, put $\alpha_n=f(a_n)$. For $r=\infty$ the ratio
limit above identifies $L_f(a,r)$ with $A_\infty(\alpha)$. For
$r<\infty$ the map $x_n\mapsto\e^{f(ra_n)}x_n$ identifies it with
$A_1(\alpha)$. Indeed, $(f(ra_n)-f(ta_n))/\alpha_n$ tends to
$h(r)-h(t)>0$, and these limits decrease to zero as $t\uparrow r$.
For fixed $t$ choose $k$ with $1/k<h(r)-h(t)$.
Conversely, for fixed $k$ choose $t$ with $h(r)-h(t)<1/k$.
Both weight comparisons hold for all sufficiently large $n$
and yield both continuous inclusions. Merge all exponent sequences of
each type in nondecreasing order with multiplicities. This is a
permutation of the tagged coordinates, as each bounded interval
contains only finitely many terms. The assertion follows from
Corollary~\ref{family}.

Suppose $\rho=\infty$. A finite nonzero $r$ can be reduced to
$1$ or $-1$ by replacing $a$ by $|r|a$. As before, merge the sequences
within each group. List the nonempty groups in the following order,
suppressing the sequences in the notation,
\[
   L_f(\cdot,\infty),\quad L_f(\cdot,1),\quad A_\infty,\qquad
   A_1,\quad L_f(\cdot,-1),\quad L_f(\cdot,0).
\]
We show that every continuous operator from a later group to an
earlier one is compact. It suffices to bound the image of one
fixed norm ball in all target norms, since the target is nuclear.
Write $p_v$ for the weighted $\ell_1$ norm at level $v$ in the target.
A bound on columns extends to the whole space by summation. The first three groups
belong to $\dI$, the last three to $\dII$, so the proof of
Theorem~\ref{mixed} covers all maps from the second triple to the first.

\step{Maps from $A_\infty(b)$ to $L_f(a,r)$ for $r=1,\infty$}
Choose $d>0$ with
$p_0(Te_j)\bnd\e^{d b_j}$. Given $0<v<r$, choose $v<u<r$ and
$h>0$ with $p_u(Te_j)\bnd\e^{h b_j}$. For any $0<\theta<1$,
$f(va_i)\le\theta f(ua_i)+O(1)$. H\"older's inequality gives
\[
       p_v(Te_j)\bnd p_0(Te_j)^{1-\theta}p_u(Te_j)^\theta
                     \bnd \e^{(d+1)b_j}
\]
on taking $\theta h\le1$.

\step{Maps from $L_f(b,r)$ to $A_1(a)$ for $r=-1,0$}
Put $c=|r|$ and denote the target norms by $p_k$. Choose $u>c$
with $p_1(Te_j)\bnd\exp(-f(ub_j))$ and fix $c<d<u$.
For $k>1$ take $\theta=1/(2k-1)$. Since $p_{2k}(Te_j)\bnd1$,
\[
 p_k(Te_j)\le p_1(Te_j)^\theta p_{2k}(Te_j)^{1-\theta}
       \bnd\exp(-\theta f(ub_j))\bnd\exp(-f(db_j)).
\]

\step{Maps from $L_f(b,1)$ to $L_f(a,\infty)$}
Choose $0<u<d<h<1$ with $p_0(Te_j)\bnd\exp f(ub_j)$.
For fixed $v>0$ split the sum defining $p_v(Te_j)$ at $va_i=d b_j$.
On $va_i\le d b_j$ it is bounded by a constant times
$\exp(f(ub_j)+f(db_j))\bnd\exp f(hb_j)$.
On $va_i>d b_j$ choose $t>v/d$. Monotonicity of the increments
of $\phi$ and the ratio limit give, for all large $j$,
\[
 f(ta_i)-f(va_i)\ge f((td/v)b_j)-f(db_j)\ge f(b_j).
\]
Since $p_t(Te_j)\bnd\exp f(b_j)$, this part is bounded uniformly in $j$.

\step{Maps from $L_f(b,0)$ to $L_f(a,-1)$}
Choose $u>0$ with $p_{-2}(Te_j)\bnd\exp(-f(ub_j))$
and fix $0<h<d<u/2$. For $1<v<2$ consider $p_{-v}(Te_j)$.
On $a_i\le d b_j$ the contribution is bounded by a constant times
$\exp(f(2d b_j)-f(ub_j))\bnd\exp(-f(hb_j))$.
On $a_i>d b_j$ choose $1<t<v$. As above, for all large $j$,
\[
 f(va_i)-f(ta_i)\ge f(vdb_j)-f(tdb_j)\ge f(hb_j).
\]
Since $p_{-t}(Te_j)\bnd1$, the same fixed input level $-h$ works
for every $v$. This proves the last compactness assertion.

For one projection, split off the first nonempty group by
Corollary~\ref{splitblock}. The map into this group from the remaining
finite product is compact by the preceding estimates. Repeat and
apply Theorem~\ref{main} on each group. All changes used to form
the groups preserve coordinate projections. The same argument applies
on coordinate subspaces, with finite factors handled by linear algebra.
Induction as in Corollary~\ref{family} finishes the proof.
\end{proof}

For nuclear power series spaces of finite type, Mitiagin
\cite[Proposition~14, p.~133]{M} obtained the classification of
complemented subspaces and an automorphism of the ambient space
carrying a prescribed unconditional basis of the range onto a
rescaled subsequence of the unit vectors. See also Vogt
\cite[Theorem~1.8]{V82}. For infinite type, Mitiagin posed the
corresponding classification problem \cite[Question~15, p.~134]{M}
and proved the result under the additional assumption that the
complemented subspace has an unconditional basis
\cite[Proposition~15a, p.~136]{M}. For Kondakov's announcement
\cite[Theorem~2]{K00} see Section~\ref{intro}.

\appendix
\section{Positive projections on arbitrary K\"othe spaces}\label{positive}
In Propositions~\ref{counter1} and~\ref{counter2} all nonzero columns
were used. For a general positive projection some columns may be
redundant. Citing his earlier work, Kondakov
\cite[p.~81 of the Russian original]{K90} observed that the range of
a positive projection on a Montel K\"othe space has an unconditional
basis. For $\lambda^1(A)$ we give an explicit selection rule which
requires neither regularity nor the Montel property.

\begin{proposition}\label{poscols}
Let $E=\lambda^1(A)$ for any K\"othe matrix with positive entries,
and let $P=(p_{ij})$ be a continuous projection with nonnegative
entries. There exists $J\subseteq\{j:p_{jj}>0\}$ such that
$(Pe_j)_{j\in J}$ is an absolute basis of $Y=P(E)$. In fact, for
$y\in Y$ and $p_r(x)=\sum_i a_r(i)|x_i|$,
\begin{equation}\label{colformula}
 y=\sum_{j\in J}\frac{y_j}{p_{jj}}Pe_j,\qquad
 \sum_{j\in J}\frac{|y_j|}{p_{jj}}p_r(Pe_j)=p_r(P|y|).
\end{equation}
\end{proposition}

\begin{proof}
Put $B=\{i:Pe_i\ne0\}$, and write $f_i(y)=y_i$ on $Y$.
The coordinates in $B$ determine each $y\in Y$, since
$y=\sum_{i\in B}y_iPe_i$. For such $y$ we have
$d=P|y|-|y|\ge0$ and $Pd=0$. Hence $d_iPe_i=0$ for every $i$,
and so
\[
             |y_i|=\sum_j p_{ij}|y_j|\qquad(i\in B).
\]
On $I=\{i\in B:f_i\ne0\}$ group the indices according to
proportionality of the $f_i$. If $i,j\in I$ and $p_{ij}>0$,
the last equality gives $\ker f_i\subseteq\ker f_j$. Thus $i,j$
are in the same class.

Fix $j\in I$. Since $Pe_j$ is a nonzero vector of $Y$, it has
a nonzero coordinate $i$ in $B$. Then $i\in I$ and $p_{ij}>0$.
Consequently the restriction of $Pe_j$ to $B$ is supported exactly
on the class of $j$, as proportional nonzero functionals vanish
simultaneously. In particular $p_{jj}>0$.

Thus $I=\{j:p_{jj}>0\}$, and on $I$ the relation $p_{ij}>0$
is precisely the equivalence relation above. Choose the least index
of each class to form $J$.
For $y\in Y$, its restriction to the class of $j$ agrees with
that of $(y_j/p_{jj})Pe_j$. The series in \eqref{colformula}
therefore converges on $B$ in every restricted weighted $\ell_1$
norm, by disjointness. Extend by zero off $B$ and apply $P$.
This gives the first equality since $PD_B=P$ and $P^2=P$.
The coordinates in $J$ give uniqueness and continuous coefficient
functionals. Apply the expansion to $P|y|\in Y$, whose $j$th
coordinate is $|y_j|$ for $j\in J$. Additivity of $p_r$ on
nonnegative vectors gives the second equality.
\end{proof}

The selection reflects the structure of nonnegative idempotent
matrices described by H\"ogn\"as and Mukherjea
\cite[\S1.7, Theorem~1.18]{HM}. Their bounded row sum hypothesis
can be arranged here. Take $h\in E$ with strictly positive
coordinates, for instance $h_i=2^{-i}/a_i(i)$, and put $v=h+Ph$.
Then $Pv\le2v$, so the idempotent matrix $(p_{ij}v_j/v_i)$ has
row sums at most two. The proof above works directly in $E$ and
also gives the norm identity. For the related description of nuclear
Fr\'echet lattices see Fern\'andez and Naranjo
\cite[proof of Theorem~2.9]{FN}.

\section{Two applications of the basis theorem for \texorpdfstring{$s$}{s}}\label{applications}
Both arguments below invoke \cite[Theorem~2]{DK}. We indicate how
Theorem~\ref{main} supplies the required step in each case.

\step{Power series representations}
Debrouwere \cite[Theorem~3.10]{Deb} uses the basis theorem in
the proof of a representation result for nuclear Fr\'echet spaces.
Let $X$ be an infinite-dimensional nuclear Fr\'echet space with
$(DN)$ and $(\Omega)$. By Meise and Vogt
\cite[Proposition~31.7]{MV}, $X$ is isomorphic to a complemented
subspace of $s$. Theorem~\ref{main}(ii) gives $X\simeq s_J$ for
some $J=\{j_1<j_2<\cdots\}$. Thus $X$ is a power series space of
infinite type with exponent sequence $(\log(1+j_k))_{k\ge1}$.
Indeed, the weights of $s_J$ are $(1+j_k)^{r-1}$.
This gives the representation used in \cite[Theorem~3.11]{Deb}
for spaces of entire functions with rapid decay on strips.

\step{Whitney extension operators}
In the setting of Goncharov \cite[p.~50, after (5.1)]{Gon}, let
$K$ be a compact subset of the interior of a closed cube $B$ and
suppose that the restriction map $\pi\colon C^\infty(B)\to
\mathcal E(K)$ admits a continuous linear right inverse $W$.
Since $W\pi$ is a projection on $C^\infty(B)\simeq s$ with range
$W\mathcal E(K)$, Theorem~\ref{main}(i) yields an absolute basis
$(u_n)$ of $\mathcal E(K)$ with coefficient functionals $(\xi_n)$.
Consequently the given extension operator has the representation
$Wf=\sum_n\xi_n(f)Wu_n$ of \cite[(5.1)]{Gon}, with absolute
convergence in $C^\infty(B)$.

\section*{Use of AI tools}
The author used ChatGPT (OpenAI) to explore proof strategies, develop
candidate arguments and counterexamples, and search for related work.
A complete list of model versions is unavailable.
The author asked the tool to examine successive drafts independently for
gaps in proofs and for possible overlap with earlier results, in particular
for the space $s$. The author determined the scope of the paper and
selected the arguments for inclusion.
The author used ChatGPT (OpenAI) to draft and revise the English text,
organize the exposition and prepare the \LaTeX{} source. The author
reviewed and edited the resulting text and takes full responsibility for
the content of the article.

\end{document}